\documentclass[11pt,reqno,letterpaper]{amsart}
\usepackage[T1]{fontenc}
\usepackage[utf8]{inputenc}
\usepackage{lmodern}
\usepackage[letterpaper,hmargin=1.02in,vmargin=0.96in,headheight=14pt,headsep=15pt]{geometry}
\usepackage{amsmath,amssymb,mathtools}
\usepackage[expansion=false]{microtype}
\usepackage{booktabs,array}
\usepackage{tikz}
\definecolor{inkblue}{RGB}{19,64,101}
\definecolor{inkgreen}{RGB}{8,87,84}
\usepackage[unicode,bookmarksnumbered,colorlinks,linkcolor=inkblue,
  citecolor=inkgreen,urlcolor=inkblue]{hyperref}
\hypersetup{pdftitle={Weyl-type character and dimension formulas for orthosymplectic Lie superalgebras},
 pdfauthor={Haibo Chen, Yang Chen, Yucai Su, and Chunguang Xia},
 pdfsubject={Representation theory of Lie superalgebras},
 pdfkeywords={orthosymplectic Lie superalgebra, character formula,
  weight diagram, isotropic root, Hankel determinant, Euler polynomials}}
\usepackage{bookmark}
\allowdisplaybreaks[1]
\numberwithin{equation}{section}
\newtheorem{theorem}{Theorem}[subsection]
\newtheorem{proposition}[theorem]{Proposition}
\newtheorem{lemma}[theorem]{Lemma}
\newtheorem{corollary}[theorem]{Corollary}
\theoremstyle{definition}
\newtheorem{example}[theorem]{Example}
\theoremstyle{remark}
\newtheorem{remark}[theorem]{Remark}

\newcommand{\osp}{\mathfrak{osp}}
\newcommand{\gl}{\mathfrak{gl}}
\newcommand{\eps}{\varepsilon}
\newcommand{\Z}{\mathbb Z}

\newcommand{\C}{\mathbb C}
\newcommand{\A}{\mathcal A}
\newcommand{\Lc}{\mathcal L_c}
\newcommand{\dc}{d_c}
\newcommand{\Pl}{\mathcal P_\lambda}
\newcommand{\ind}[1]{\mathbf 1_{\{#1\}}}
\DeclareMathOperator{\tail}{tail}

\DeclareMathOperator{\ch}{ch}
\DeclareMathOperator{\KW}{KW}
\newcommand{\arxiv}[1]{\href{https://arxiv.org/abs/#1}{\mbox{\textup{arXiv:}\texttt{#1}}}}

\title[Orthosymplectic characters and dimensions]
{Weyl-type character and dimension formulas\\ for orthosymplectic Lie superalgebras}
\author[H. Chen]{Haibo Chen$^{1}$}
\author[Y. Chen]{Yang Chen$^{1}$}
\author[Y. Su]{Yucai Su$^{1,*}$}
\author[C. Xia]{Chunguang Xia$^{2}$}

\newcommand{\corremail}{\href{mailto:yucaisu@jmu.edu.cn}{\texttt{yucaisu@jmu.edu.cn}}}
\makeatletter
\renewcommand{\@setauthors}{%
  \begingroup
  \centering
  \author@andify\authors
  \vspace{4pt}%
  {\normalfont\normalsize\authors\par}
  \vspace{6pt}%
  {\normalfont\footnotesize
   $^{1}$School of Science, Jimei University, Xiamen, Fujian 361021, China\par
   $^{2}$School of Mathematics, China University of Mining and Technology,
   Xuzhou, Jiangsu 221116, China\par
   \vspace{3pt}%
   $^{*}$Corresponding author\quad Yucai Su\quad \corremail\par}
  \vspace{4pt}%
  \endgroup
}
\makeatother
\date{}
\subjclass[2020]{Primary 17B10, Secondary 17B20, 05A05}
\keywords{Orthosymplectic Lie superalgebra, Weyl character formula,
isotropic root, atypicality, weight diagram, linear extension, Hankel determinant, Euler polynomials}
\begin{document}
\begin{abstract}
Every finite-dimensional irreducible $\osp(m\mid 2n)$-module of
integral highest weight admits a Weyl-type character formula with
a fixed maximal isotropic set. Its $k$ roots, where $k$ is the
atypicality, are perpendicular to every shifted exponent and form
a set of maximal cardinality for each of them. A labeled rooted
forest determines the coefficients and the exact support. If
$s$ crosses lie in the tail and $b_*$ forest roots must be marked,
precisely $2^{k-s-b_*}$ terms occur. All $2^{k-s}$ candidate
alternants are linearly independent. We derive the formula from
the Gruson--Serganova expansion by counting weighted linear
extensions and evaluating order-polytope volumes. For $k>0$,
signed polarization reduces the dimension calculation to at most
$2^{k-1}$ Hankel determinants of order $k$ per alternant, hence
at most $2^{2k-s-b_*-1}$ in all. For every $k\ge2$ we exhibit infinitely
many non-tame modules whose characters are given by one alternant
and whose dimensions are given by one Hankel determinant of Euler
polynomials. The dimension formula determines the sign of these
determinants and gives an integral normalization.
\end{abstract}
\maketitle

\section{Introduction}\label{sec:intro}

For a typical finite-dimensional irreducible $\osp(m\mid2n)$-module,
one Weyl alternant determines the ordinary character and hence
the dimension. When an isotropic root is perpendicular to the
shifted highest weight, the typical formula fails. We study how
the configuration of these roots controls the form and length of
a Weyl-type expansion in the atypical case.

Cheng, Lam and Wang \cite{CLW} solved the irreducible character
problem for a parabolic category $\mathcal O$ containing the
finite-dimensional irreducible modules. Their super duality relates
orthosymplectic Lie superalgebras to classical Lie algebras of
types $B$, $C$ and $D$. At infinite rank the equivalences identify
both irreducible modules and parabolic Verma modules. In particular,
the coefficients expressing the former characters in terms of the
latter agree on the two sides \cite[Theorems~4.6, 4.8 and~5.4]{CLW}.
The identification extends to the parabolic Kazhdan--Lusztig
polynomials themselves \cite[Theorem~4.13]{CLW}. Truncation then
recovers the finite-rank characters \cite[Lemma~3.2 and
Remark~4.9]{CLW}.

For finite-dimensional modules, Gruson and Serganova \cite{GS}
expand the irreducible character in Euler characters. In the
formulation of Gorelik and Heidersdorf \cite[Corollary~4.8.1]{GH2},
the source weight of each term determines its isotropic denominator
and its coefficient is a signed path count. The denominator can
change in both size and content. Even at fixed rank and atypicality
the number of source weights can grow without bound.

\begin{quote}
\itshape
Can one choose a common isotropic set of maximal cardinality for
every exponent and bound the number of terms by the atypicality
alone?
\end{quote}

We answer this question for all integral highest weights. Starting
from the Euler expansion, we sum over the sources and index the
result by markings of a forest attached to the target weight.
A test on the roots of this forest determines exactly which
coefficients vanish. The same markings govern the determinant
calculation of the dimension. Throughout, the ordinary character
counts both parities with the same sign.

\subsection{Main results}\label{sec:overview}
Fix the mixed positive system of Section~\ref{sec:weights}.
Let $W$ be the even Weyl group. Write
$\Delta_{\bar0}^+,\Delta_{\bar1}^+$ for the sets of positive even
and odd roots and $\rho_{\bar0},\rho_{\bar1}$
for their respective half sums. Set
$\rho=\rho_{\bar0}-\rho_{\bar1}$ and
\[
 R=\frac{\prod_{\alpha\in\Delta_{\bar0}^+}(1-e^{-\alpha})}
          {\prod_{\beta\in\Delta_{\bar1}^+}(1+e^{-\beta})},
 \qquad
 \KW(x,S)=\sum_{w\in W}\det(w)\,
 w\!\left(\frac{e^x}{\prod_{\gamma\in S}(1+e^{-\gamma})}\right).
\]
Let $\operatorname{at}(x)$ be the largest size of a linearly
independent set of mutually orthogonal isotropic roots perpendicular
to $x$. The atypicality $k=\operatorname{at}(\lambda+\rho)$ counts
the pairs of orthogonal and symplectic coordinates of equal
absolute value, each coordinate used at most once. The weight
diagram records these pairs as crosses. Its tail consists of $s$
crosses at the boundary, with the sign convention of
Section~\ref{sec:tuple}.

\begin{theorem}[A common maximal isotropic set]\label{thm:preview}
Let $L(\lambda)$ be a finite-dimensional irreducible
$\osp(m\mid2n)$-module of integral highest weight and atypicality
$k$. There is a set $\Gamma$ of $k$ mutually orthogonal positive
isotropic roots such that
\begin{equation}\label{eq:introchar}
 Re^\rho\ch L(\lambda)=\sum_{i=1}^{M} b_i\KW(\nu_i,\Gamma),
 \qquad b_i\in\mathbb Q\setminus\{0\},\qquad M\le 2^{k-s}.
\end{equation}
Every $\nu_i$ is perpendicular to $\Gamma$ and satisfies
$\operatorname{at}(\nu_i)=k$. The alternants are linearly independent.
A rooted forest on the $k$ crosses, with labels from the diagram,
determines the $\nu_i$, the $b_i$ and the exact value of $M$.
\end{theorem}

The forest records containment of the arches joining crosses to
blanks. Number the tail vertices first and the remaining crosses from left to right. Put
$D=\{s+1,\ldots,k\}$.
A choice of marks $T\subseteq D$ gives a candidate exponent by
passing each mark's label down the tree until the next mark.
Vertices reached by no mark receive zero. Denote the corresponding
coefficient by $b_T$, allowing it to vanish. Let $a_j$ be the position
of cross $j$ after deleting the core of unpaired coordinates, and
let $c\in\{0,1\}$ be the boundary parameter of
Section~\ref{sec:tuple}. Theorem~\ref{thm:exact} gives the precise
rule
\[
 B(a)=\{j\in D:j\text{ is a forest root and }a_j>2(j-1)+c\},
 \qquad b_T\ne0\ \Longleftrightarrow\ B(a)\subseteq T.
\]
Thus $M=2^{k-s-|B(a)|}$, and the bound in \eqref{eq:introchar}
is attained for every $s$ and $k$ with $0\le s\le k$.
Proposition~\ref{prop:indep} proves independence for \emph{all}
$2^{k-s}$ candidates, including those with zero coefficient.
This gives uniqueness within this family. Other choices of exponents
can yield shorter formulas.

\begin{theorem}[Hankel determinants for the dimension]\label{thm:previewdim}
Let $D_\Gamma(x)$ denote the value at the identity of
$\KW(x,\Gamma)/(Re^\rho)$ for the exponents in \eqref{eq:introchar}.
Then
\begin{equation}\label{eq:introdim}
 \dim L(\lambda)=\sum_{i=1}^{M}b_iD_\Gamma(\nu_i).
\end{equation}
Suppose $k>0$ and write such an exponent as
$x=v_{\rm core}+\sum_{j=1}^k y_j\gamma_j$, with $v_{\rm core}$
its unpaired part. For the scalar $C$ and the Hankel matrices
$H(y_j)$ of Section~\ref{sec:hankel},
\[
 D_\Gamma(x)=2^{mn-2k+1}C
 \sum_{\substack{\epsilon\in\{-1,1\}^k\\ \epsilon_1=1}}
 \left(\prod_{j=1}^k\epsilon_j\right)
 \det\!\left(\sum_{j=1}^k\epsilon_j H(y_j)\right).
\]
This requires at most $2^{k-1}$ Hankel determinants of order $k$
per alternant and at most $2^{2k-s-|B(a)|-1}$ in \eqref{eq:introdim}.
If the distinct $y_j$ have multiplicities $m_1,\ldots,m_q$, then
$\bigl\lfloor\frac12\prod_{\ell=1}^q(m_\ell+1)\bigr\rfloor$
determinants suffice for $D_\Gamma(x)$. One suffices when all
$y_j$ coincide.
\end{theorem}

The multiplicities count vertices receiving the same label.
In the direct specialization each alternant gives $2^{mn-k}$
evaluations of the even Weyl dimension polynomial. The two even
root systems contribute identical Vandermonde factors in the
squared paired coordinates. Their product leads to the Hankel
matrices, whose entries still depend on the rank and the weight.

\begin{theorem}[Single alternants and determinants]\label{thm:previewone}
Suppose $k>0$, $s=0$ and $a_1>c$. If the reduced positions in
each tree are consecutive integers, the character admits a
single-alternant formula with the same $\Gamma$. In particular,
for every $k\ge2$ the modules of $\osp(2k\mid2k)$ with highest
weights
\[
 \lambda_N=(N+k,\ldots,N+1\mid N+k,\ldots,N+1),
 \qquad N\in\Z_{\ge0},
\]
are non-tame of atypicality $k$. With $E_j$ denoting the
classical Euler polynomials, their dimensions are
\[
 \dim L(\lambda_N)=
 \frac{(-1)^{\binom{k}{2}}\,2^{2k^2-1}}{\prod_{j=0}^{2k-1}j!}
 \det\!\bigl(E_{2p+2q+1}(N+k+1)\bigr)_{0\le p,q<k}.
\]
\end{theorem}

The determinant in this formula has sign $(-1)^{\binom{k}{2}}$ for all integers
$k\ge1$ and $N\ge0$. Corollary~\ref{cor:euledet} states the sign
and integrality properties entirely in terms of Euler polynomials.

For this family the number of nonzero Euler coefficients grows as
$N^k/k!$ for fixed $k$ and $N\to\infty$, even though the Lie
superalgebra and the atypicality stay fixed. Table~\ref{tab:comparison}
compares the three expansions. The final column gives the counts for
$(103,102,101\mid103,102,101)$ in $\osp(6\mid6)$.
\begin{table}[htbp]
\centering
\caption{Nonzero terms for $\lambda_N$ in $\osp(2k\mid2k)$.}
\label{tab:comparison}
\small
\renewcommand{\arraystretch}{1.18}
\begin{tabular}{@{}llcr@{}}
\toprule
Expansion & Isotropic set & Number of terms & $k=3,\ N=100$\\
\midrule
Euler characters & Varies with the source &
 $\sum_{j=0}^{k}\binom{N+k}{j}$ & $182\,208$\\[2pt]
Forest alternants & Fixed, of size $k$ & $2^{k-1}$ & $4$\\
Changed exponent & Same set & $1$ & $1$\\
\bottomrule
\end{tabular}
\end{table}

For tame modules the Kac--Wakimoto formula \cite{CK} uses a
Borel for which a maximal isotropic set consists of simple roots
perpendicular to the shifted highest weight. Theorem~\ref{thm:one}
keeps the Borel fixed and replaces each tree's labels by their
maximum. For $\lambda_N$ with $k\ge2$ the new exponent cannot be
a shifted highest weight of a finite-dimensional module for this
Borel (Proposition~\ref{prop:nontame}).

\subsection{The boundary and the proof}
For the general linear Lie superalgebra, Su and Zhang \cite{SZ1}
used restricted permutations and compositions to obtain character
and dimension formulas. Sergeev \cite{S1,S2} described the
numerator by a graph polynomial and the Euler coefficients by
admissible numberings. When $s=0$ and $a_1>c$, cutting our forest
gives precisely the coefficients of Sergeev's graph polynomial
(Section~\ref{sec:forest}). In this range every root is marked and
each component contributes its number of linear extensions divided
by the factorial of its size, up to sign.

At the orthosymplectic boundary, several crosses can lie at one
site. A move can have multiplicity two or move two tail crosses at
once. Take $c=0$, source $b=(0,0)$ and target $a=(0,2)$. There are two
orders of the disjoint target arches, with weights $2$ and $1$.
There are two paths through $(0,1)$ and one direct path
(Example~\ref{ex:orders}). Thus even the set of vertices assigned
zero does not determine the multiplicity. In Sergeev's formula for
$\mathfrak q(n)$ all admissible numberings for fixed diagrams have
the same weight \cite[Corollary~4.8]{S3}.

Starting with the Euler expansion in Section~\ref{sec:euler},
we count paths by weighted linear extensions of the target forest
(Theorem~\ref{thm:A}). For each order, we align the source pairs
by Weyl group operations and sum finite geometric series to obtain
the common denominator. Volumes of order polytopes with varying
bounds then separate the positive labels from the zero labels.
Proposition~\ref{prop:product} factors the contribution of the
zero labels into a product in which only the first factor can
vanish. This yields the support criterion. A determinant in the
Euler basis proves independence. Sections~\ref{sec:dim}
and~\ref{sec:examples} give the dimension formulas and applications.
Numbered citations use the arXiv versions listed below when available.

\section{Weight diagrams and Euler normalization}\label{sec:weights}

\subsection{Roots and coordinates}
Let $\mathfrak g=\osp(m\mid2n)$ over $\C$ and write $m=2r+\delta$ with $\delta\in\{0,1\}$.
Put $\eta=\delta/2$. In the notation
\[
 x=(x_1,\ldots,x_r\mid y_1,\ldots,y_n)
   =\sum_p x_p\eps_p+\sum_q y_q\delta_q ,
\]
the basis is orthogonal with $(\eps_p,\eps_p)=1$ and
$(\delta_q,\delta_q)=-1$. We take $\lambda$ in the integral span
of this basis. The mixed base of \cite[\S3.1]{GH2} has alternating
suffix $(\delta\eps)^{\min(r,n)}$ for even $m$ and
$(\eps\delta)^{\min(r,n)}$ for odd $m$, preceded by the excess
letters of the more numerous kind. Here a letter $\delta$ denotes
a symplectic coordinate. The letters of each kind are indexed from
left to right. The even positive roots are $\eps_i\pm\eps_j$,
$\delta_p\pm\delta_q$ for $i<j$, $p<q$, and $2\delta_p$, together
with $\eps_i$ for odd $m$. For every unlike pair of letters take
their sum and the earlier minus the later as odd positive roots.
For odd $m$ add the roots $\delta_p$. Thus $|\Delta_{\bar1}^+|=mn$.

For $1\le i\le\min(r,n)$ set
\[
 \beta_i=\begin{cases}
 \delta_{n+1-i}-\eps_{r+1-i},&m\text{ even},\\
 \eps_{r+1-i}-\delta_{n+1-i},&m\text{ odd},
 \end{cases}
 \qquad S_h=\{\beta_1,\ldots,\beta_h\},\quad S_0=\varnothing .
\]
These are mutually orthogonal isotropic simple roots. For a set $S$
of mutually orthogonal isotropic roots use the notation
\[
 \A(f)=\sum_{w\in W}\det(w)w(f),\qquad
 \KW(x,S)=\A\left(\frac{e^x}{\prod_{\gamma\in S}(1+e^{-\gamma})}\right).
\]
We localize the group algebra of formal exponentials at the indicated
denominators. All characters count the two parities with the same sign.

\subsection{From a weight to a tuple}\label{sec:tuple}
In $\lambda+\rho$ pair orthogonal and symplectic coordinates of equal
absolute value, with multiplicity. Each pair gives a cross. Record
the unpaired entries, with their sides, as the \emph{core}. There
are exactly $k$ crosses. Indeed, two independent orthogonal isotropic
roots cannot share a coordinate, and disjoint pairs give such a
family by a choice of signs. Write $\operatorname{at}(x)$ for this
maximum at $x$, so $k=\operatorname{at}(\lambda+\rho)$.

We use the diagram conventions of \cite[\S\S3.3--3.5]{GH2}.
For even $m$, first take the branch with last orthogonal coordinate
nonnegative. The pairs $(0,0)$ form the tail. Put $z=1$ if an
orthogonal zero remains in the core and $z=0$ otherwise. For odd
$m$ put $z=0$. In this case the tail pairs are $(-1/2,1/2)$, with the orthogonal
coordinate first. At the boundary $1/2$ a positive sign distinguishes
one additional ordinary pair $(1/2,1/2)$. If a core mark occurs
there, all crosses at that site belong to the tail. In both parities
use the last $s$ places on each side for the tail, pairing positions
$r+1-i,n+1-i$ for $1\le i\le s$. An unpaired boundary entry or an
ordinary boundary pair precedes the tail.

Put $c=z+\delta$. Label each ordinary pair of absolute value $v$ by
$v+\eta$. Label core entries by the same rule, omitting an even zero,
and let $F$ be the set of positive core labels. Put $\phi(0)=0$ and
let $\phi(j)$ be the $j$th positive integer outside $F$ for $j>0$.
If $A_{s+1}<\cdots<A_k$ are the ordinary labels, the reduced tuple is
\[
 a=(0^s,a_{s+1},\ldots,a_k),\qquad
 A_i=\phi(a_i)\ (1\le i\le k),\qquad A_i=0\ (i\le s).
\]
The path calculation uses $a_i$, whereas the exponents use $A_i$.
For $k=0$ both tuples are empty.

\begin{example}[Removing the core]\label{ex:core}
Take $\mathfrak g=\osp(7\mid4)$ and
$\lambda+\rho=(3/2,1/2,-1/2\mid3/2,1/2)$.
Here $r=3$, $\delta=1$, $\eta=1/2$ and $z=0$, so $c=1$.
The pair in positions $(3,2)$ is $(-1/2,1/2)$ and belongs to
the tail. The pair in positions $(1,1)$ is $(3/2,3/2)$.
The second orthogonal coordinate $1/2$ remains in the core.
Writing $>$ for an unpaired orthogonal entry, the two occupied
sites of the weight diagram are
\[
 \renewcommand{\arraystretch}{1.15}
 \begin{array}{r|cc}
  \text{absolute value}&1/2&3/2\\ \hline
  \text{symbols}&\underset{>}{\times}&\times\\[2pt]
  \text{pair}&\text{tail}&\text{ordinary}\\
  \text{label before deletion}&0&2\\
  \text{reduced label}&0&1
 \end{array}
\]
The core excludes the positive label $1$. Thus $F=\{1\}$ and
$\phi(j)=j+1$ for $j>0$. Deleting the core leaves the tail in
place and makes the ordinary cross the first available positive
label. We obtain
\[
 k=2,\qquad s=1,\qquad a=(0,1),\qquad A=(0,2).
\]
We return to this weight in Section~\ref{sec:numerical}.
\end{example}

\subsection{The Euler expansion}\label{sec:euler}
Fix a target $\lambda$ with reduced tuple $a$. For a source $\mu$
with the same core write $b$ for its reduced tuple and $h=\tail(b)$.
The type $t$ of the block is determined by the boundary as in
Table~\ref{tab:norm}. Set
\[
 N(x)=\sum_{x_i>0}(x_i-c),\qquad j_0=1,\qquad
 j_h=2^{h-1+c}h!\quad(h>0).
\]

\begin{table}[htbp]
\centering
\caption{Normalization for a source with $h$ tail crosses.}
\label{tab:norm}
\small
\renewcommand{\arraystretch}{1.16}
\begin{tabular}{@{}ccclcc@{}}
\toprule
$(\delta,z)$ & $t$ & $c$ & Boundary in the original diagram
   & $N(b)$ & $j_h$ for $h>0$\\
\midrule
$(0,0)$ & $0$ & $0$ & No orthogonal zero in the core
  & $\sum_i b_i$ & $2^{h-1}h!$\\
$(1,0)$ & $1$ & $1$ & Odd orthogonal dimension
  & $\sum_i b_i+h-k$ & $2^h h!$\\
$(0,1)$ & $2$ & $1$ & Orthogonal zero in the core
  & $\sum_i b_i+h-k$ & $2^h h!$\\
\bottomrule
\end{tabular}
\end{table}

\begin{lemma}[Euler normalization]\label{lem:euler}
For each $b$ admitting an increasing path to $a$ there is a unique
compatible source $\mu=\mu(b)$. Its Euler character is
$E_b=\KW(\mu+\rho,S_h)/(j_hRe^\rho)$. With $\dc(a,b)$ counting
the increasing paths of Section~\ref{sec:arches}, the
Gruson--Serganova formula becomes
\begin{equation}\label{eq:51}
 R e^\rho\ch L(\lambda)
   =\sum_b(-1)^{N(a)-N(b)}\frac{\dc(a,b)}{j_h}\KW(\mu+\rho,S_h).
\end{equation}
\end{lemma}

\begin{proof}
For $k=0$ there is just the empty path at $\lambda$, with
$N(\varnothing)=0$, and \eqref{eq:51} is the typical formula.
Suppose $k>0$. The map $\operatorname{howl}$ of
\cite[\S3.7]{GH1} sends the block to the principal block of
$\osp(2k+t\mid2k)$. It preserves tails and identifies the path
graphs, including their increasing path counts
\cite[\S\S4.4.1--4.4.2]{GH2}. In types $0$ and $2$ we delete the
positive core sites and retain the zero site, including its
orthogonal mark in type $2$. The resulting ordinary positions are
$b_i$ for $i>h$. In type $1$ each such position is $b_i-1$, the
number of available sites strictly to its left. The sign of the type $1$ diagram is chosen
to preserve $h$. Applying $\tau^{-1}$ of \cite[\S3.5.2]{GH2}
now gives type $2$ positions $b_i$. In particular, a cross at
zero in excess of the tail goes to site $1$. The edge polynomials
and the endpoint labels used for increasing paths are transported
by this bijection \cite[\S\S4.4.3--4.4.4]{G1}.

Only type $0$ still requires a choice of sign. A diagram is signed
precisely when its tail is empty. A move cannot increase the tail,
and once a sign occurs it is preserved \cite[\S4.4.1]{G1}.
Thus a path to an unsigned target is unsigned throughout. For a
signed target, use its sign from the first signed vertex onwards.
This lifts each reduced path uniquely, even when its source is
unsigned. In particular there is no factor of two from the two
branches. Restoring the ordinary labels $\phi(b_i)$ and the core
recovers the source in the original block.

By \cite[\S3.5]{GH2}, the norm $\|\mu\|$ is the sum of the positions
before applying $\tau^{-1}$ in type $1$, and the sum of the positions
in types $0,2$ with the correction $h-k$ in type $2$. This gives
$N(b)$ in every case, since
$\sum_{i>h}(b_i-1)=\sum_i b_i+h-k$.
Proposition~4.3(i) of \cite{GH2} gives the
stated $E_b$ with the tail roots of Section~\ref{sec:weights} and
the factors in Table~\ref{tab:norm}. Substitution in the path formula
\cite[Theorems~3 and~4]{GS}, in the form of
\cite[Corollary~4.8.1]{GH2}, gives \eqref{eq:51}.
\end{proof}

Theorem~\ref{thm:sharp} will show that the sources are precisely the
tuples with $b_i\le a_i$ for every $i$.

\section{Increasing paths and weighted linear extensions}\label{sec:graph}

\subsection{Arches and moves}\label{sec:arches}
We compute the path coefficient $\dc(a,b)$ in \eqref{eq:51}, with
target $a$ and source $b$. Fix $k$ and $c\in\{0,1\}$. A reduced
diagram $a=(0^s,a_{s+1},\ldots,a_k)$ has $s=\tail(a)$ crosses at
zero and one at each site of $X(a)=\{a_{s+1}<\cdots<a_k\}$ in
$\Z_{>0}$. Equivalently, a set $X$ of at most $k$ positive sites
determines a diagram with tail height $H=k-|X|$. All remaining
positive sites are blanks.

Match each positive cross, from right to left, to the first unused
blank on its right. These are the ordinary arches. Give the remaining
blanks $u_1<u_2<\cdots$, called free blanks, to the tail crosses
from bottom to top, assigning $1+c$ endpoints to the bottom cross
and two to each other cross. Number the arches from $1$ to $k$,
first the tail from top to bottom, then the ordinary arches from
left to right. The interval of a tail arch extends from zero to
its last endpoint.

The following are all the moves in the path graph
\cite[\S\S5.2.1--5.2.3]{G1}. In each case $j$ is a blank in the
source diagram and is the label $b'(e)$ of the edge.
\begin{enumerate}
\item[(i)] For an ordinary arch $(p,q)$, move its cross to $j$ if
$p<j\le q$.
\item[(ii)] If $H>0$, move one tail cross to $j\le u_{2H-1+c}$.
Count two copies precisely when $c=0$, $H\ge2$ and $j\le u_1$.
\item[(iii)] For a tail arch with two endpoints $(u,v)$ below the
top arch, move two tail crosses to $u,j$ if $u<j\le v$.
\end{enumerate}

To check the multiplicities, let $l(p,j)$ count crosses minus blanks
strictly between $p$ and $j$. We use the endpoint label $b'(e)$ in place of the index $b(e)$
of the arriving cross. On consecutive edges, strict decreases of
the two labels are equivalent and adjacent endpoint labels are
distinct \cite[Corollary~4.4.4(iv)]{G1}. Thus a weak increase of
the indices is a strict increase of the endpoints. Each distinct
degree in the edge polynomial gives one copy of the edge
\cite[\S\S4.4.3 and~4.5.1]{G1}. In (i) the only degree is $l(p,j)$.
In (ii) the top arch ends at the $(2H-1+c)$th free blank and the
degree is $2(H-1)+c+l(0,j)$. When $c=0$, the bottom arch ends at
$u_1$ and also permits degree $l(0,j)$ for $j\le u_1$. The two
degrees are distinct exactly when $H\ge2$.

For the exceptional move (iii), number tail arches from the bottom
temporarily. If arch $d$ has two endpoints, they are
$u=u_{2d-2+c}$, $v=u_{2d-1+c}$, where $2d-2+c\ge1$.
There are $2d-3+c$ free blanks before $u$. Each lowers the
balance by one, and the intervening ordinary arches contribute zero. Thus the positive odd
integer required in \cite[Definition~6]{GS} is
\[
  2(H-2)+c+l(0,u)=2(H-d)-1,
\]
which excludes exactly the top arch. The second destination may be
any blank in $(u,v]$, including an endpoint of an ordinary arch.
The degree is $l(u,j)$ and the label is the larger destination $j$,
so the move contributes one edge. We count paths with strictly
increasing labels, distinguish parallel edges and include the empty
path. Crosses at zero are indistinguishable.

For example, let $c=1$ and take the diagram $(0,0,2)$. Its ordinary
arch is $(2,3)$ and the two tail arches have endpoints $(1,4)$
and $(5,6)$, from bottom to top. All three kinds of move can have
label $3$ in this diagram.
\[
 \begin{array}{rcll}
 (0,0,2)&\xrightarrow{\ 3\ }&(0,0,3)&\text{ordinary},\\
 (0,0,2)&\xrightarrow{\ 3\ }&(0,2,3)&\text{single tail},\\
 (0,0,2)&\xrightarrow{\ 3\ }&(1,2,3)&\text{exceptional}.
 \end{array}
\]
The last move uses $u=1$ and $j=3$, even though the blank at $3$
is matched to the ordinary cross.

\begin{lemma}[Arch order]\label{lem:order}
For $i<j$, the interval of $i$ strictly contains that of $j$ precisely when
\begin{equation}\label{eq:21}
 i\prec_a j
 \quad\Longleftrightarrow\quad
 a_l-a_i<2(l-i)+c\,\ind{a_i=0}\quad(i<l\le j).
\end{equation}
\end{lemma}

\begin{proof}
Read sites from left to right, pushing each positive cross onto a
stack. A blank pops the last cross, or is free if the stack is empty.
This implements the matching above, so ordinary arches are disjoint
or nested and contain no free blank. For $a_i>0$ its cross must stay
on the stack until $a_j$. The balance of crosses over blanks starting
at $a_i$ is smallest in each gap just before the next cross $a_l$,
where it equals $2(l-i)-(a_l-a_i)$. This gives \eqref{eq:21}.

The tail is a chain. For $i\le s<j$ its $i$th arch ends at free blank
number $2(s-i)+1+c$. The number of free blanks before $a_j$ is the
largest excess of blanks over crosses in any prefix before $a_j$,
since precisely the free blanks set new records. Including the empty
prefix, this number is
$\max(0,\max_{s<l\le j}\{a_l-2(l-s)+1\})$.
Requiring it to be less than $2(s-i)+1+c$ gives \eqref{eq:21}.
The endpoint then lies beyond the entire arch of $j$.
\end{proof}

\begin{figure}[htbp]
\centering
\begin{tikzpicture}[x=0.80cm,y=0.80cm,font=\small,
  arch/.style={line width=.8pt,draw=inkblue},
  vertex/.style={circle,draw=inkblue,minimum size=5.4mm,inner sep=0pt,
    line width=.65pt,fill=white,font=\small}]
  \foreach \p in {0,...,10}{
    \node[font=\footnotesize] at (\p,-.5) {$\p$};
  }
  \foreach \p in {0,2,3,5,9}{\node at (\p,0) {$\times$};}
  \foreach \p in {1,4,6,7,8,10}{\node at (\p,0) {$\circ$};}
  \foreach \a/\b/\j in {0/1/1,3/4/3,5/6/4,9/10/5}{
    \draw[arch] (\a,.21) .. controls (\a,.95) and (\b,.95) ..
       (\b,.21) node[pos=.5,above,inner sep=1.5pt,font=\footnotesize] {$\j$};
  }
  \draw[arch] (2,.21) .. controls (2,2.45) and (7,2.45) ..
       (7,.21) node[pos=.5,above,inner sep=1.5pt,font=\footnotesize] {$2$};
  \draw[black!35] (11,-.63) -- (11,2.12);
  \node[vertex] (v1) at (12,1.45) {$1$};
  \node[vertex] (v2) at (13.65,1.45) {$2$};
  \node[vertex] (v3) at (12.85,.02) {$3$};
  \node[vertex] (v4) at (14.45,.02) {$4$};
  \node[vertex,double,double distance=1.25pt] (v5) at (15.3,1.45) {$5$};
  \draw[arch] (v3) -- (v2) -- (v4);
\end{tikzpicture}
\caption{Arches and their forest for $a=(0,2,3,5,9)$ and $c=0$.
Numbers below the diagram are sites, and numbers above the arches
are vertex indices. The double circle marks the forced vertex.}
\label{fig:arches}
\end{figure}
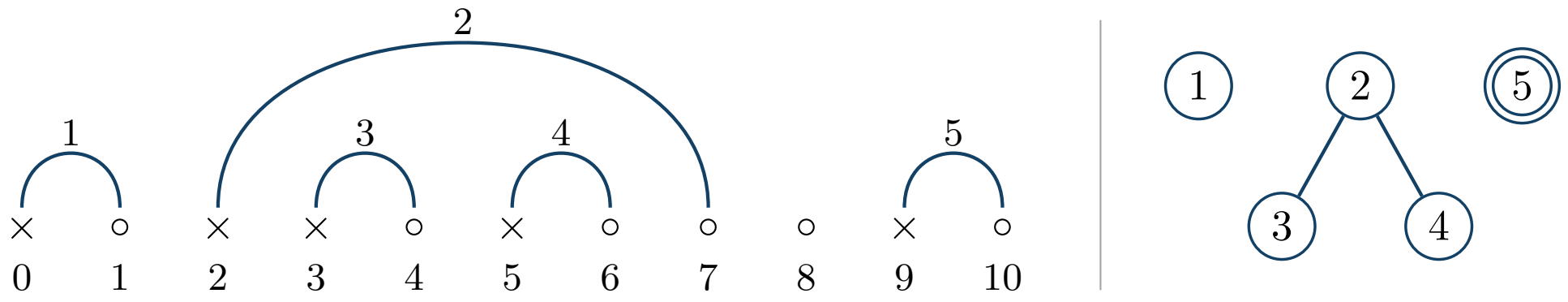

Figure~\ref{fig:arches} illustrates the order for $c=0$ and
$a=(0,2,3,5,9)$. The ordinary crosses at $3$ and $5$ use blanks $4$
and $6$, leaving $7$ for the cross at $2$. The first free blank is
$1$, so the tail arch ends there. Thus the forest has roots $1,2,5$,
and arch $2$ has children $3,4$. Only the ordinary root $5$ passes
the test $a_j>2(j-1)+c$, since $a_2=2$ and $a_5=9$.
The three optional marks give eight terms.
Section~\ref{ex:branch} computes two of their coefficients.

Write $\Lc(a)$ for the linear extensions of this order, listing
outer arches before inner ones. For $\sigma\in\Lc(a)$ and
$h=\tail(b)$ put
\begin{align}
 \ell_i(\sigma)&=\#\{j>i:\sigma(j)<\sigma(i)\},
 &Q_i&=a_{\sigma(i)}-2\ell_i(\sigma),\label{eq:22}\\
 M_h(\sigma)&=\#\{i\le h:Q_i>c\},
 &e(a,h)&=\ind{c=0,\ s=0,\ h>0}.\label{eq:23}
\end{align}
We use $\ind{E}$ for the indicator of $E$.

For a fixed order $\sigma$ the first $h$ positions correspond to
the zeros of the source. Each of these positions contributes a
factor of two when $Q_i>c$ and a factor of one otherwise. The
correction $2^{-e(a,h)}$ removes one factor of two precisely when
a nonempty tail disappears in type $c=0$. We derive these factors
by deleting arches in Section~\ref{sec:deletion}.

\begin{theorem}[Weighted linear extensions]\label{thm:A}
For reduced diagrams of size $k$,
\begin{equation}\label{eq:24}
 \dc(a,b)=
 \sum_{\substack{\sigma\in\Lc(a)\\ b_i\le a_{\sigma(i)}\ (1\le i\le k)}}
      2^{M_h(\sigma)-e(a,h)} .
\end{equation}
All exponents are nonnegative. For $h<s$ the sum is empty, and
for $k=0$ the empty permutation contributes one.
\end{theorem}

Theorem~\ref{thm:sharp} will give the exact support and the largest
possible multiplicity for fixed tail lengths. The following example
shows why the weights in \eqref{eq:24} are needed.

\begin{example}\label{ex:orders}
For $c=0$, $a=(0,2)$ and $b=(0,0)$ the arches are disjoint.
The orders $(1,2)$ and $(2,1)$ give $Q=(0,2)$ and $(0,0)$,
respectively. Here $h=2$, $e(a,h)=0$ and $M_h$ takes the values
$1$ and $0$. Thus $\dc(a,b)=2^1+2^0=3$. The first move to
$(0,1)$ is doubled by rule (ii), whereas the move to $(0,2)$ is
single. The paths, with labels above the arrows, are
\[
 (0,0)\xrightarrow{\ 1\ }(0,1)\xrightarrow{\ 2\ }(0,2)
 \quad\text{(two copies)},\qquad
 (0,0)\xrightarrow{\ 2\ }(0,2)\quad\text{(one copy)}.
\]
\end{example}

For $s=h=0$ the map $i\mapsto a_{\sigma(i)}$ gives exactly the
admissible numberings with source bounds in
\cite[Definition~3.7 and Corollary~4.13]{S2}, equivalently the
bounded injections $a_{\sigma(i)}\mapsto b_i$ in
\cite[Theorem~3.3]{S1}. This identifies the indexing sets.
For $\mathfrak q(n)$ the numberings in \cite[Corollary~4.8]{S3}
have a common factor for fixed diagrams, and grouping introduces
the multiplicity of the zero fiber \cite[Theorem~4.16]{S3}.
In Example~\ref{ex:orders} the two orders have the same zero
fiber but different weights.

\subsection{The columns of the inverse path matrix}\label{sec:inverse}
Restrict to $X\subseteq [N]=\{1,\ldots,N\}$, $|X|\le k$.
Let $\mathsf{E}_j$ count edges of label $j$, with sources indexing columns.
Every such edge fills $j$, so $\mathsf{E}_j^2=0$. The path matrix $D$ and
its inverse $C$ satisfy
\begin{equation}\label{eq:31}
 D=(I+\mathsf{E}_N)\cdots(I+\mathsf{E}_1),\qquad C=(I-\mathsf{E}_1)\cdots(I-\mathsf{E}_N).
\end{equation}
Thus $C$ counts decreasing paths with sign $(-1)^{\rm length}$.
The largest occupied position never decreases, so the entries
stabilize once $N$ contains both diagrams. Define a diagonal matrix
$M$ and polynomials in commuting variables by
\[
 M_{XX}=2^{\ind{c=0,\ |X|=k}},\qquad
 P_{c,k}(X)=\sum_Y(MCM^{-1})_{YX}z^Y,\qquad z^Y=\prod_{j\in Y}z_j.
\]
Each column is finite since the first label of a decreasing path
is bounded for a fixed source.

Gruson and Serganova \cite[\S13, Propositions~8 and~9]{GS} cancel
irregular decreasing paths and pair exceptional moves with successive
tail moves. We give a direct product formula in the normalization
needed for the recursion in Section~\ref{sec:deletion}. To see the
two diagonal changes of basis, put $S_{XX}=(-1)^{N(x)}$ for the
tuple $x$ with positive sites $X$. The signed transition matrix
in \eqref{eq:51} is $SDS^{-1}$, with inverse $SCS^{-1}$.
In $MCM^{-1}$ the ratio $M_{YY}/M_{XX}$ is two precisely for paths
with $c=0$ that start with a nonempty tail and end with an empty
one. It is one on all other paths, since tail height cannot increase.
This supplies the factor two when the last bottom cross leaves
the tail.

\begin{proposition}\label{prop:col}
Let $\mathcal O$ be the ordinary arches and $\mathcal T$ the endpoint
pairs of the two-endpoint tail arches of $X$. Then
\begin{equation}\label{eq:32}
 P_{c,k}(X)=
 \prod_{(p,q)\in\mathcal O}(z_p-z_q)
 \prod_{(u,v)\in\mathcal T}(1-z_u-z_v)
 \begin{cases}
 1-2z_{u_1},&c=0,\ H>0,\\
 1,&\text{otherwise}.
 \end{cases}
\end{equation}
\end{proposition}

\begin{lemma}\label{lem:adjacent}
Let $I_p$ insert a cross and a blank at $p,p+1$, shifting old
sites $j\ge p$ two steps right. Let $T_p$ shift variable indices
in the same way. For $|X|\le k-1$,
\begin{equation}\label{eq:33}
 P_{c,k}(I_pX)=(z_p-z_{p+1})T_pP_{c,k-1}(X).
\end{equation}
\end{lemma}

\begin{proof}
For labels above $p+1$ the inserted pair stays intact. The cross
cannot move that far and its blank is unavailable as a first
exceptional endpoint. The pair leaves the stack and free-blank
count unchanged, so deleting it identifies these moves, with
multiplicities, with those of labels at least $p$ on the smaller diagram.

With the exterior sites fixed, write $v,w$ for the basis vectors
with local patterns cross--blank and blank--cross, respectively.
The occupied site gives $\mathsf{E}_pv=0$. Moving the inserted
cross from $p$ to $p+1$ contributes $w$ to $\mathsf{E}_{p+1}v$.
We match the other arrivals at $p+1$ from $v$ with arrivals at
$p$ from $w$.

\smallskip
\noindent\emph{Ordinary moves.}
The starting cross must be on the stack immediately before $p$.
The new cross in $v$ leaves all these older crosses on the stack
until $p+1$, so precisely the same starting sites are possible.

\smallskip
\noindent\emph{Single tail moves.}
A bound $j\le u_t$ means that fewer than $t$ free blanks precede
$j$. This count is the same before $p+1$ in $v$ and before $p$
in $w$. It gives both the upper bound on $j$ and the test for a
double edge. The tail heights agree.

\smallskip
\noindent\emph{Exceptional moves.}
The first endpoint must be strictly before $p$ in both patterns.
Its free-blank index is unchanged, and the same prefix count
tests the upper bound on the second endpoint.

\smallskip
In each case the same sites are vacated and both $p,p+1$ end up
occupied. The correspondence therefore preserves the resulting
diagram and the edge multiplicity. We obtain
$\mathsf{E}_{p+1}v=w+\mathsf{E}_pw$. Since $\mathsf{E}_p^2=0$,
\begin{equation}\label{eq:34}
 \begin{aligned}
 (I-\mathsf{E}_p)(I-\mathsf{E}_{p+1})v
   &=(I-\mathsf{E}_p)(v-w-\mathsf{E}_pw)\\
   &=v-w-\mathsf{E}_pw+\mathsf{E}_pw=v-w.
 \end{aligned}
\end{equation}
Here the two copies of $\mathsf{E}_pw$ come from paths of opposite
signs, one using a single arrival and the other two successive
arrivals. For lower labels the moves depend only on the prefix
through the arrival and the tail height. Both patterns therefore carry the same
remaining factors. Insertion preserves the height at source and
target, hence also the diagonal correction.
\end{proof}

\begin{lemma}\label{lem:alltail}
For $k>0$,
\begin{equation}\label{eq:35}
 P_{c,k}(\varnothing)=
 \begin{cases}
 (1-2z_1)\prod_{d=1}^{k-1}(1-z_{2d}-z_{2d+1}),&c=0,\\
 \prod_{d=1}^{k}(1-z_{2d-1}-z_{2d}),&c=1.
 \end{cases}
\end{equation}
\end{lemma}

\begin{proof}
On a decreasing path from the all-tail diagram, all positive crosses
lie above the next label $j$. Indeed, if this holds before a move,
the sites through $j$ are free blanks. The move fills $j$ or the
pair $j-1,j$, in which case the next label cannot be $j-1$.
This proves the assertion inductively and excludes ordinary moves.

At height $H>0$ a single move requires $j\le m_H=2H-1+c$.
Every exceptional move uses an original pair $(j-1,j)$ since
$m_H$ keeps its parity. For such a pair and $H\ge2$, successive
single moves at $j,j-1$ require $j\le m_H$ and $j-1\le m_H-2$,
equivalently $j\le m_H-2$ by parity. This is exactly the condition
for the exceptional move below the top arch. Neither single move
is doubled, since for $c=0$ site $1$ belongs to no pair.
If a final set contains a complete pair, take the rightmost one.
Its two sites were filled together or by consecutive single moves.
Exchanging these choices preserves the final set and the diagonal
factor and reverses the sign. This cancels all such paths.

Any choice of at most one site per pair, and optionally $1$ for
$c=0$, is attained by single moves in decreasing order. Each
higher pair has used at most one cross, so the current $m_H$ still
reaches the chosen pair. For $c=0$ omitting $1$ leaves a tail.
Choosing $1$ gives two copies if $H>1$ just before the last move.
If $H=1$ the move empties the tail and $M$ supplies the factor two.
Multiplying the signed choices gives \eqref{eq:35}.
\end{proof}

\begin{proof}[Proof of Proposition~\ref{prop:col}]
Remove the rightmost positive cross and the blank following it.
All remaining arches compress unchanged in order. Iterating
Lemma~\ref{lem:adjacent} reduces the product to Lemma~\ref{lem:alltail}
or to $P_{c,0}(\varnothing)=1$.
\end{proof}

\subsection{Deleting innermost arches}\label{sec:deletion}
We expand $z^{X(b)}$ in the columns \eqref{eq:32}. At any cutoff
$z_j=0$ for $j>N$, columns with $\max X>N$ vanish and the others
form a basis of the span of square-free monomials of degree at most $k$
by \eqref{eq:31}. Hence column coefficients are unique and compatible
under projection.

Let $\mathsf{S}_d$ shift all variable indices by $d$. Starting in type $1$,
insert $1+c$ initial blanks and a bottom tail cross, changing the
type to $c$. Denote this insertion by $J_c$. By \eqref{eq:32},
\begin{equation}\label{eq:41}
 P_{c,k}(J_cX)=B_c\mathsf{S}_{1+c}P_{1,k-1}(X),\qquad
 B_0=1-2z_1,\quad B_1=1-z_1-z_2.
\end{equation}
For $X\ne\varnothing$ and $x=\max X$, telescoping gives
\begin{equation}\label{eq:42}
 z^X=\sum_{p\ge x}(z_p-z_{p+1})T_p z^{X\setminus\{x\}}.
\end{equation}
Indeed $T_p$ fixes the smaller monomial. For $X=\varnothing$, $k>0$, use
\begin{equation}\label{eq:43}
 1=B_c \mathsf{S}_{1+c}1+\sum_{p\ge1}(1+\ind{p>c})(z_p-z_{p+1})T_p1.
\end{equation}
The sum is $2z_1$ or $z_1+z_2$, respectively. Expand recursively
at size $k-1$ in type $c$ under $T_p$ and type $1$ under $\mathsf{S}_{1+c}$.
By \eqref{eq:33} and \eqref{eq:41} this inserts one arch at a time,
starting from $1$ at size zero. Only $p\le N$ contributes at cutoff $N$,
since neither substitution decreases indices.

Fix the output column $P_{c,k}(X(a))$. The first recursive choice
is the last insertion, hence the first deletion from $a$. Write
$\sigma(i)$ for the original arch removed at size $i=k,k-1,\ldots,1$.

\begin{lemma}\label{lem:delete}
Before the source bounds are imposed, the resulting permutations
are precisely $\Lc(a)$, each once. At an ordinary deletion the
current site $p_i$ and type $c_i$ satisfy
\begin{equation}\label{eq:44}
 p_i=Q_i+\xi_i,\quad c_i=c+\xi_i,\quad
 \xi_i=\ind{c=0,\ \exists j>i:\ a_{\sigma(j)}=0}.
\end{equation}
All $Q_i$ are nonnegative and those at tail deletions are zero.
\end{lemma}

\begin{proof}
An innermost ordinary arch is adjacent, since every interior site
belongs to an inner arch. An innermost tail arch is the bottom one,
with the first $1+c_i$ sites blank, since any intervening positive
cross would close before its last endpoint. These deletions invert
$I_{p_i}$ and $J_{c_i}$ uniquely and preserve all other containments.
Thus they remove successive maximal elements in Lemma~\ref{lem:order}.

For a surviving positive cross, a previously deleted arch of smaller
index lay wholly to its left, since an enclosing arch could not be
deleted first. Larger indices cause no shift. The $\ell_i$ shifts
each remove two sites except for the original bottom arch when
$c=0$, which removes one and changes the type to $1$. This proves
\eqref{eq:44} and $Q_i\ge0$. Tail indices occur in increasing
order in $\sigma$ and have $\ell_i=0$.
\end{proof}

\begin{lemma}[Suffix bounds]\label{lem:suffix}
For every $\sigma\in\Lc(a)$,
\begin{equation}\label{eq:45}
 \min_{j\ge i} Q_j=\min_{j\ge i}a_{\sigma(j)}
 \qquad(1\le i\le k).
\end{equation}
\end{lemma}

\begin{proof}
The smallest index in the suffix has inversion count zero and
coordinate equal to the right side $u$. If $u=0$, use
Lemma~\ref{lem:delete}. Otherwise, for each $j\ge i$ the $\ell_j$
smaller indices following $\sigma(j)$ have ordinary arches wholly
to its left. Their $2\ell_j$ distinct endpoints lie in
$[u,a_{\sigma(j)})$, so $Q_j\ge u$.
\end{proof}

\begin{proof}[Proof of Theorem~\ref{thm:A}]
For $i>h$, \eqref{eq:42} requires an ordinary deletion with
$p_i\ge b_i$. All earlier deletions ($j>i$) are then ordinary,
so $\xi_i=0$. Equivalently $Q_i\ge b_i$ for all $i>h$, since these
inequalities themselves exclude tail deletions there. For $i\le h$
the bounds $Q_i\ge b_i=0$ are automatic. As $b$ is weakly
increasing, imposing $b_i\le Q_i$ for all $i$ amounts to imposing
$b_i\le\min_{j\ge i}Q_j$ for all $i$. Lemma~\ref{lem:suffix}
turns these into $b_i\le a_{\sigma(i)}$ for all $i$.
In particular $h\ge s$ is necessary.

For $i\le h$, \eqref{eq:43} gives weight one for a tail deletion
and $1+\ind{p_i>c_i}=1+\ind{Q_i>c}$ otherwise. The total weight
$2^{M_h}$ contributes to the $(X(a),X(b))$ entry of
$(MCM^{-1})^{-1}=MDM^{-1}$. Recovering $D$ multiplies this entry by
\[
 \frac{M_{X(b),X(b)}}{M_{X(a),X(a)}}=
 2^{\ind{c=0,\ h=0}-\ind{c=0,\ s=0}}=2^{-e(a,h)}.
\]
When $e(a,h)=1$ all arches are ordinary and $Q_i=p_i\ge1$,
so $M_h=h\ge1$. This proves \eqref{eq:24}.
\end{proof}

\subsection{Support and evaluation}
\begin{theorem}\label{thm:sharp}
We have $\dc(a,b)>0$ exactly when $b_i\le a_i$ for all $i$.
For $0\le s\le h\le k$,
\[
 \max_{\tail(a)=s,\ \tail(b)=h}\dc(a,b)
 =\binom hs(k-s)!\,2^{h-s-\ind{c=0,\ s=0,\ h>0}}.
\]
\end{theorem}
\begin{proof}
If $b_i\le a_i$ for all $i$, the identity order contributes. Conversely, an admissible
order gives at least $k-i+1$ coordinates of $a$ at least $b_i$.
The $s$ tail indices occur in order within the first $h$ positions,
leaving at most $\binom hs(k-s)!$ choices and $M_h\le h-s$.
Take $b_i=\max(0,i-h)$, $a_i=0$ for $i\le s$ and $a_i=2i+k+c$
otherwise. The ordinary arches are disjoint and outside the tail.
All counted orders qualify and every ordinary index $p=\sigma(i)$
gives $Q_i\ge a_p-2(p-1)>c$.
\end{proof}

\begin{proposition}\label{prop:ideals}
For each order ideal $I\subseteq[k]$, initialize $\mathsf{d}(I)=\ind{I=\varnothing}$.
Process ideals by increasing size. For $i=|I|+1$ and each minimal
$p$ of $[k]\setminus I$ with $a_p\ge b_i$, put
$\ell=p-1-|I\cap[p-1]|$, where $[0]=\varnothing$, and update
\[
 \mathsf{d}(I\cup\{p\})\ \longleftarrow\
 \mathsf{d}(I\cup\{p\})+\mathsf{d}(I)\,2^{\ind{i\le h,\ a_p-2\ell>c}}.
\]
Then $\dc(a,b)=2^{-e(a,h)}\mathsf{d}([k])$.
\end{proposition}
\begin{proof}
The prefix set $I$ is an ideal. Appending $p$ leaves exactly
$\ell$ smaller indices unused, independently of the completion.
Thus the update adds the weight of every admissible prefix once.
Apply Theorem~\ref{thm:A}. For $k>0$ there are at most $k2^{k-1}$
candidate updates, since $p\notin I$.
\end{proof}

\section{A fixed isotropic set and the forest coefficients}\label{sec:chars}

We first align the isotropic pairs of the source weights with those
of the target. Summing over the sources then produces a common
denominator. Next we group the exponents by the forest and determine
exactly which coefficients survive. Finally we prove independence by
exhibiting a nonsingular minor of the coefficient matrix in the
Euler basis.

Suppose first that $m$ is odd or that we are on the nonnegative
branch for even $m$.
Set $\gamma_i=\beta_i$ for $i\le s$. For $i>s$ let $p_i,q_i$ be
the positions of the ordinary pair with coefficients $A_i-\eta$
and set $\gamma_i=\eps_{p_i}+\delta_{q_i}$. Put
\begin{equation}\label{eq:61}
 \Gamma=\{\gamma_1,\ldots,\gamma_k\},\qquad
 \theta=\lambda+\rho-\sum_i A_i\gamma_i
       =v_{\rm core}-\eta\sum_i\gamma_i ,
\end{equation}
where $v_{\rm core}$ is the restriction of $\lambda+\rho$ to the
unpaired coordinates. The $\gamma_i$ are positive isotropic roots
with disjoint supports, so $(\theta,\gamma_i)=0$ for all $i$.

\subsection{The numerator}
For $\sigma\in\Lc(a)$ put $L_i=\min_{j\ge i}A_{\sigma(j)}$.
Write $G_i(L)=(-1)^L X_i^L-1$ and let $\mathcal C_h$ consist of
the partitions of $h+1,\ldots,k$ into consecutive nonempty blocks.
Define
\begin{align}
 F_{\sigma,h}(X)&=\sum_{\mathcal B\in\mathcal C_h}
   \prod_{B\in\mathcal B}\left(\frac{(-1)^{|B|-1}}{|B|!}
                \prod_{i\in B}G_i(L_{\min B})\right),\label{eq:62}\\
 \Pl(X)&=(-1)^{\sum_i A_i}
    \sum_{\sigma\in\Lc(a)}\sum_{h=s}^k
       \frac{2^{M_h(\sigma)-e(a,h)}}{j_h}F_{\sigma,h}(X).
       \label{eq:63}
\end{align}
The empty partition gives $F_{\sigma,k}=1$. If the suffix contains
a tail vertex, then $L_{h+1}=0$ and the first block gives zero.

\begin{theorem}[A fixed maximal isotropic set]\label{thm:B}
Let $L(\lambda)$ have atypicality $k$ and reduced target $a$ of
tail length $s$. For the data in \eqref{eq:61}--\eqref{eq:63},
\begin{equation}\label{eq:64}
 R e^\rho\ch L(\lambda)=
 \A\left(\frac{e^\theta\Pl(e^{\gamma_1},\ldots,e^{\gamma_k})}
               {\prod_{i=1}^k(1+e^{-\gamma_i})}\right).
\end{equation}
The numerator is determined entirely by the target. Every monomial
$X^t$ in $\Pl$ satisfies
\[
 t_i=0\ (i\le s),\qquad t_i\in\{0,A_{s+1},\ldots,A_k\},\quad
 t_i\le A_i\quad(1\le i\le k).
\]
For each shifted exponent $\nu_t=\theta+\sum_i t_i\gamma_i$,
the same set $\Gamma$ is orthogonal to $\nu_t$ and has maximal size
$|\Gamma|=\operatorname{at}(\nu_t)=k$.

For a negative even target apply $\iota\colon\eps_r\mapsto-\eps_r$
to the weight data on the right for its positive partner.
\end{theorem}

Maximality here is a condition on the shifted exponent, as in the
type~I condition of \cite[\S\S1.1 and~3.2]{GH2}. We impose no
dominance assumption on $\nu_t-\rho$. Theorem~\ref{thm:group}
groups the monomials by sorting the last $k-s$ exponents.
Theorem~\ref{thm:exact} gives the exact count $2^{k-s-|B(a)|}$,
and Proposition~\ref{prop:indep} proves independence.

\subsection{Alignment of the pairs}
For the source $\mu$ of diagram $b$ write $d_i=\phi(b_i)$ and
$h=\tail(b)$.

\begin{lemma}\label{lem:align}
If $h\ge s$, then
\begin{equation}\label{eq:65}
 (-1)^{N(a)-N(b)}\KW(\mu+\rho,S_h)
  =(-1)^{\sum_i(A_i+d_i)}
   \A\left(\frac{\exp(\theta+\sum_{i>h}d_i\gamma_i)}
                   {\prod_{i\le h}(1+e^{-\gamma_i})}\right).
\end{equation}
\end{lemma}

\begin{proof}
Permute the two sets of coordinates separately to align the cores
and to match the $i$th source pair with the $i$th target pair.
The sign is $(-1)^{U(a)+U(b)}$, where
\[
 U(x)=\sum_{x_i>0}\bigl(\phi(x_i)-x_i+z\bigr).
\]
Indeed, in moving the core to the front without changing internal
orders, an ordinary pair crosses the $\phi(x_i)-x_i$ excluded
positive labels below its own and the extra zero if $z=1$.
At a tie the core already precedes the tail. A simultaneous
permutation of pairs has sign $+1$.

The first $s$ pairs are fixed and the pairs $i>h$ contribute
$(d_i-\eta)\gamma_i$ to the exponent. For $s<i\le h$ use
$\A(wf)=\det(w)\A(f)$. For even $m$ the sign
change of $\delta_{q_i}$ lies in the symplectic Weyl group and sends $\delta_{q_i}-\eps_{p_i}$ to
$-\gamma_i$. Both coefficients on this pair vanish, so the factor
$f$ left on omitting its denominator is invariant under this
reflection. Thus $\A(f)=0$, and
\[
 \A\left(\frac{f}{1+e^{\gamma_i}}\right)
 =-\A\left(\frac{f}{1+e^{-\gamma_i}}\right).
\]
This cancels the reflection sign. For odd $m$ the orthogonal Weyl
group allows a single sign change of $\eps_{p_i}$, which sends $\eps_{p_i}-\delta_{q_i}$ to $-\gamma_i$.
The identity
$e^{\gamma_i/2}/(1+e^{\gamma_i})=
 e^{-\gamma_i/2}/(1+e^{-\gamma_i})$
leaves the reflection sign unchanged. The excess tail therefore
contributes $(-1)^{\delta(h-s)}$. Since $c=z+\delta$,
\[
 N(x)+U(x)=\sum_i\phi(x_i)-\delta(k-\tail(x)).
\]
Adding the two identities modulo two and including the excess
tail gives the sign in \eqref{eq:65}.
\end{proof}

\begin{example}[An extra tail pair]\label{ex:alignment}
For $\osp(3\mid2)$ put $\beta=\eps_1-\delta_1$ and
$\gamma=\eps_1+\delta_1$. Here $\rho=-\beta/2$. The target
$\lambda=\eps_1$ has $\lambda+\rho=\gamma/2$, $a=(1)$ and $s=0$.
The source $\mu=0$ has $b=(0)$ and $h=1$. We have $c=1$,
$N(a)=N(b)=0$, $A_1=1$ and $\theta=-\gamma/2$.
The reflection changing the sign of $\eps_1$ sends $\beta$ to
$-\gamma$ and has determinant $-1$. Hence
\[
 \KW(-\beta/2,\{\beta\})
   =-\A\left(\frac{e^{\gamma/2}}{1+e^\gamma}\right)
   =-\KW(-\gamma/2,\{\gamma\}).
\]
The minus sign is $(-1)^{A_1+d_1}$ in \eqref{eq:65}. The factor
$1/j_1=1/2$ in \eqref{eq:51} is unchanged by the reflection.
\end{example}

\begin{example}[An orthogonal zero in the core]\label{ex:alignmentD}
In $\osp(6\mid2)$ take $\mu+\rho=(2,0,0\mid0)$ and consider the
two targets in the table below. The core consists of the orthogonal
entries $2,0$, so $F=\{2\}$ and $z=c=1$. The source has
$b=(0)$, $h=1$ and $N(b)=U(b)=0$. Write
$\gamma_1=\eps_p+\delta_1$ for the target pair.
\[
 \begin{array}{c|ccccc}
 \lambda+\rho & p & A_1 & a_1 & N(a) & U(a)\\ \hline
 (2,1,0\mid1) & 2 & 1 & 1 & 0 & 1\\
 (3,2,0\mid3) & 1 & 3 & 2 & 1 & 2
 \end{array}
\]
Moving the paired zero from position $3$ to $p$ crosses the core
zero in both rows and the entry $2$ only in the second. The
permutation signs are therefore $-1$ and $+1$. The symplectic
reflection sends $\delta_1-\eps_p$ to $-\gamma_1$. Its sign cancels
the sign from reversing the denominator since $\A(e^\theta)=0$.
A single orthogonal sign change is unavailable in type $D$.
The Euler signs in the two rows are $+1$ and $-1$, respectively.
Multiplying them by the permutation signs gives
\[
 (-1)^{N(a)}\KW(\mu+\rho,S_1)
 =(-1)^{N(a)+U(a)}\KW(\theta,\{\gamma_1\})
 =-\KW(\theta,\{\gamma_1\})
\]
in both rows, as predicted by $(-1)^{A_1+d_1}$ with $d_1=0$.
\end{example}

\subsection{Summation over the sources}
\begin{proof}[Proof of Theorem~\ref{thm:B}]
Put $X_i=e^{\gamma_i}$. Substitute \eqref{eq:24} and \eqref{eq:65}
into \eqref{eq:51} and fix $\sigma,h$. If a tail vertex occurs
after $h$, there is no admissible source. Otherwise, since $\phi$
preserves order, the bounds $d_i\le A_{\sigma(i)}$ on the increasing
suffix are equivalent to
\begin{equation}\label{eq:66}
 1\le d_{h+1}<\cdots<d_k,\qquad d_i\le L_i,\qquad
 d_i\notin F\quad(i>h).
\end{equation}
Only the factor $\prod_{i>h}(-1)^{d_i}X_i^{d_i}$ varies in this sum.

Keep the denominator $\prod_{i\le h}(1+X_i^{-1})$ for now.
A forbidden value repeats the absolute value of a core coefficient
on one side, and a tie in the suffix repeats a coefficient on each
side. Interchanging the two entries on one side, reversing both
signs if they are opposite, fixes the fraction and reverses the
Weyl sign. The two coordinates being exchanged occur in none
of the retained denominator factors. When two signs must be changed
on the even orthogonal side, their product is allowed in type $D$.
Thus we can include the forbidden values and ignore ties in every
sum below.

In the box $1\le d_i\le L_i$ exclude the events $d_i\ge d_{i+1}$
by inclusion and exclusion. The chosen adjacencies form consecutive
blocks. A block $B=[p,q]$ has sign $(-1)^{|B|-1}$ and imposes
$L_p\ge d_p\ge\cdots\ge d_q\ge1$, since the $L_i$ are nondecreasing.
Simultaneously permuting the pairs in this block preserves $\theta$,
the denominator and the Weyl sign. Of the $|B|!$ orders of distinct
values, exactly one decreases. Under $\A$ we can therefore sum each
$d_i$ independently up to $L_p$ and divide by $|B|!$. Now
\begin{equation}\label{eq:67}
 \sum_{d=1}^L(-1)^d X_i^d=\frac{G_i(L)}{1+X_i^{-1}} .
\end{equation}
These sums supply the remaining denominator factors and give
\eqref{eq:62}. Summing over $\sigma,h$ proves \eqref{eq:64}.

The first $h$ exponents vanish. A block starting at $p$ uses
only $0$ and $L_p$. At least one of $1,\ldots,p$ remains in the
suffix starting at $p$, so $L_p\le A_p\le A_i$ for $i$ in the
block. By \eqref{eq:61} each $\nu_t$ is orthogonal to $\Gamma$.
At each absolute value the pairs contribute equally on the two
sides, while the core contributes on at most one. The sum of
the smaller multiplicities is therefore $k$.

For even $m$ the last letter of the mixed base is $\eps_r$.
Thus $\iota$ exchanges $\delta_j-\eps_r$ and $\delta_j+\eps_r$,
and likewise $\eps_p-\eps_r$ and $\eps_p+\eps_r$ for $p<r$.
It preserves the positive root sets and $\rho$. This single
orthogonal sign change normalizes $W$ even though it lies outside
the even orthogonal Weyl group. Hence it commutes
with $\A$ and carries the whole identity to the negative branch.
In an unsigned source with $h>0$, the change from
$\delta_n-\eps_r$ to $\delta_n+\eps_r$ leaves the alternation
unchanged by the even reflection argument of Lemma~\ref{lem:align}.
\end{proof}

For $s=k$ the tail has a unique order and $\Pl=1/j_k$.
For $k=1$ and $s=0$, the two terms of \eqref{eq:63} give
\[
 \Pl(X)=X^{A_1}+\tfrac12(-1)^{A_1+1}\ind{c=1,\,a_1=1}.
\]
The correction is tested on the reduced label $a_1$.

\subsection{Grouping the ordinary exponents}\label{sec:group}

There are three steps from the numerator $\Pl$ to the product
formula for the coefficients.
First, $\Pi$ records multiplicities of labels, forgetting the
order of the ordinary pairs. For a prefix set $I$, the weight
$w(I)$ sums over its possible orders. The volume polynomial
$V_{\mathcal F\setminus I}$ sums over completions
in \eqref{eq:prefix}. Second, translating the bounds in
\eqref{eq:translate} collects all prefixes contributing to the
same set $K$ of zero labels, with total signed weight $u(K)$.
Cutting the remaining forest in \eqref{eq:forestint} determines
the positive labels. Finally, Section~\ref{sec:exact} expresses
$u(K)$ through the weighted volume $W_K(t)$. Integrating one
tree at a time gives the product in \eqref{eq:weightprod} and
identifies the possible vanishing factors.

Let $\mathcal F$ be the forest of all arches, directed from parent
to child as in Lemma~\ref{lem:order}. Put $D=\{s+1,\ldots,k\}$
and $d=k-s$. For a subset $P$ of vertices let $\mathcal L(P)$
be its linear extensions in the induced order and set
\[
 e(P)=|\mathcal L(P)|,\qquad f(P)=e(P)/|P|!,\qquad f(\varnothing)=1.
\]
An ideal contains all ancestors of each of its vertices. Denote by
$\mathcal J$ the ideals containing $[s]$. For $I\in\mathcal J$
and $h=|I|$, any $\tau\in\mathcal L(I)$ can begin an extension
of $\mathcal F$. The first $h$ inversion counts $\ell_i$ depend
only on $\tau$, since they count the smaller labels still unused.
Define
\begin{equation}\label{eq:weights}
 w(I)=\frac1{j_h}\sum_{\tau\in\mathcal L(I)}2^{M_h(\tau)-e(a,h)},
 \qquad
 u(K)=\sum_{\substack{I\in\mathcal J\\I\subseteq K}}
       (-1)^{|K\setminus I|}w(I)f(K\setminus I)
 \quad(K\in\mathcal J).
\end{equation}

Mark the vertices of $T\subseteq D$. Starting at $i$ and moving
toward the root, put $t_i(T)=A_j$ for the first marked vertex $j$
encountered, or $t_i(T)=0$ if there is none. Write
\[
 K_T=\{i:t_i(T)=0\},\qquad C_j(T)=\{i:t_i(T)=A_j\}\quad(j\in T).
\]
Then $K_T\in\mathcal J$, and each $C_j(T)$ is a tree rooted at $j$.
Put $\mathcal K(T)=\KW(\theta+\sum_i t_i(T)\gamma_i,\Gamma)$,
applying $\iota$ to the weight data on the negative even branch.

\begin{theorem}[Grouped character formula]\label{thm:group}
Sorting the last $d$ exponents in \eqref{eq:63} and collecting
equal lists gives
\begin{equation}\label{eq:group}
 \begin{aligned}
 R e^\rho\ch L(\lambda)&=\sum_{T\subseteq D} b_T\,\mathcal K(T),\\
 b_T&=(-1)^{\sum_i(A_i+t_i(T))+k-|K_T|-|T|}
            u(K_T)\prod_{j\in T}f(C_j(T)).
 \end{aligned}
\end{equation}
In particular there are at most $2^d$ terms.
\end{theorem}

\begin{proof}
Permuting the ordinary pairs simultaneously preserves $\theta$,
the full denominator and the Weyl sign. We may therefore record an
exponent list by the multiplicity of each positive entry. On the
monomials of \eqref{eq:63} use the linear map
\[
 \Pi(X^v)=\prod_{j\in D}Z_j^{\#\{i:v_i=A_j\}},
 \qquad z_j=(-1)^{A_j}Z_j .
\]
It respects products on disjoint sets of variables. The total
degree of the image determines the number of zeros. The tail
positions always carry zero, so this records exactly the result
of sorting the ordinary positions.

For $0<x_{s+1}<\cdots<x_k$ and $P\subseteq D$, let $V_P(x)$
be the volume of
\[
 0<y_i<x_i\quad(i\in P),\qquad
 y_i<y_j\quad(i,j\in P,\ i\prec_a j).
\]
Set $V_\varnothing=1$. When all upper bounds are $1$, the closure
is Stanley's order polytope \cite[Definition~1.1]{St}. Its volume
is $V_P(\mathbf 1)=f(P)$, since the simplices for its linear
extensions each have volume $1/|P|!$. With distinct upper bounds
the regions cut out by different orders need no longer have equal
volumes.

Fix a prefix on $I\in\mathcal J$, $|I|=h$.
Its completions $\sigma$ partition the region for
$P=\mathcal F\setminus I$ up to ties by the increasing orders
of the $y_{\sigma(i)}$, $i>h$. For one such order we may replace
each upper bound by $x_{\ell(p)}$ at position $p$, where
$\ell(p)=\min_{j\ge p}\sigma(j)$. As in \eqref{eq:66}, exclude
adjacent violations of the increasing order. A block $[p,q]$
imposes decreasing order with common bound $x_{\ell(p)}$, so
\begin{equation}\label{eq:vol}
 V_{\mathcal F\setminus I}(x)=
 \sum_{\text{completions }\sigma}\ \sum_{\mathcal B\in\mathcal C_h}
 \prod_{B=[p,q]\in\mathcal B}
       \frac{(-1)^{|B|-1}x_{\ell(p)}^{|B|}}{|B|!}.
\end{equation}
This gives a polynomial on the indicated chamber, and the same
argument works for every $P$. We use these polynomials at formal
arguments. As $L_p=A_{\ell(p)}$, each factor $G_i(L_p)$ becomes
$z_{\ell(p)}-1$ under $\Pi$. Prefixes missing a tail vertex give
zero, whence
\begin{equation}\label{eq:prefix}
 (-1)^{\sum_i A_i}\Pi(\Pl)=
       \sum_{I\in\mathcal J}w(I)V_{\mathcal F\setminus I}(z-\mathbf 1).
\end{equation}

To remove the translation, split the region for $V_P(x+v\mathbf 1)$,
$v>0$, at height $v$. The coordinates below $v$ form an ideal $J$
of volume $v^{|J|}f(J)$, by partitioning the cube into total orders.
Subtract $v$ from the remaining coordinates. All comparisons across
the cut hold automatically, giving
\begin{equation}\label{eq:translate}
 V_P(x+v\mathbf 1)=
 \sum_{J\ \mathrm{ideal\ of}\ P} v^{|J|}f(J)V_{P\setminus J}(x).
\end{equation}
This polynomial identity holds also at $v=-1$. Since the ideals of
$\mathcal F\setminus I$ are exactly $K\setminus I$ for ideals
$K\supseteq I$, we obtain
\begin{equation}\label{eq:transformed}
 (-1)^{\sum_i A_i}\Pi(\Pl)
       =\sum_{K\in\mathcal J}u(K)V_{\mathcal F\setminus K}(z).
\end{equation}

Finally, for $P=\mathcal F\setminus K$ exclude the violations
$y_i\ge y_j$ on the edges $i\to j$ of $P$. A chosen set $E'$ of
edges gives components $\mathcal D(E')$, including isolated vertices.
In each component $C$ the values decrease down the tree, so the
bound $x_{\min C}$ at its root suffices for every vertex. Reversing
the orders of its coordinates gives $e(C)$ admissible orders. Thus
\begin{equation}\label{eq:forestint}
 V_P(x)=\sum_{E'\subseteq E(P)}(-1)^{|E'|}
            \prod_{C\in\mathcal D(E')}f(C)x_{\min C}^{|C|}.
\end{equation}
Let $T$ be the set of component roots. As $P$ is closed under
descendants, it is the union of the full subtrees rooted at $T$.
This recovers $K=K_T$. The retained edges are exactly those entering
vertices of $P\setminus T$, giving $k-|K_T|-|T|$ edges and components
$C_j(T)$. Conversely each $T\subseteq D$ determines such a pair
$(K,E')$. Its positive exponents have distinct values
$\{A_j:j\in T\}$, determining $T$. Now \eqref{eq:transformed}
and $z_j=(-1)^{A_j}Z_j$ give \eqref{eq:group}.
\end{proof}

The coordinate bounds in Theorem~\ref{thm:B} alone allow more
lists. For $d=2$, write $A=A_{s+1}$ and $A'=A_{s+2}$. They allow
$(0,0),(0,A),(0,A'),(A,A),(A,A')$, whereas \eqref{eq:group}
has at most four terms. We next determine exactly which terms remain.

\subsection{The tail contribution and exact support}\label{sec:exact}

Only ordinary roots of the full forest can be forced marks. Put
\[
 B(a)=\{j\in D:j\text{ is a root of }\mathcal F,\
                        a_j>2(j-1)+c\},\qquad b_*=|B(a)|.
\]

We first isolate the orders in \eqref{eq:weights} for which an
ordinary vertex contributes a factor of one. We then express $u(K)$
as the value at zero of a polynomial obtained from a weighted volume.

For $j\in D$, let $n_j$ and $\tau_j$ be its numbers of strict
ordinary and tail ancestors, respectively. Let $g_j$ count the free
blanks before $a_j$ prior to the assignment of tail endpoints. Put
\[
 \kappa_j=1+g_j+n_j-2(s-\tau_j),\qquad
 H=\{j\in D:\kappa_j=c\},\qquad
 c_s=\begin{cases}1,&s=0,\\2^{1-s-c},&s>0.\end{cases}
\]
For an order of an ideal containing $j$, let $v_j$ count the
vertices of smaller index that are incomparable with $j$ and
precede it in that order.

\begin{lemma}[The doubling condition]\label{lem:doubling}
If $\sigma(i)=j\in D$ in a linear extension of $\mathcal F$, then
\begin{equation}\label{eq:qmin}
 Q_i=\kappa_j+2v_j,\qquad \kappa_j\ge c+n_j.
\end{equation}
Thus $Q_i>c$ fails precisely when $j\in H$ and $v_j=0$. For every
$I\in\mathcal J$ one has
\begin{equation}\label{eq:prefixfactor}
 w(I)=\frac{c_s}{|I|!}\sum_{\tau\in\mathcal L(I)}
       \prod_{j\in H\cap I}\left(1-\tfrac12\ind{v_j=0}\right).
\end{equation}
\end{lemma}
\begin{proof}
Each earlier ordinary arch either contains $j$ or ends before
$a_j$. Counting the sites before $a_j$ and the smaller indices
unused at position $i$ gives
\[
 a_j=1+g_j+n_j+2(j-1-s-n_j),\qquad
 \ell_i=j-1-\tau_j-n_j-v_j.
\]
Subtracting $2\ell_i$ yields \eqref{eq:qmin}. If $s>\tau_j$, the
bottom $s-\tau_j$ tail arches use $2(s-\tau_j)-1+c$ free blanks
before $a_j$. If $s=\tau_j$, use $1+g_j\ge c$. In particular,
a vertex of $H$ has no ordinary ancestor.

Write $h=|I|$. An order of $I$ extends to an order of the whole
forest. For a vertex in the prefix all smaller indices outside
$I$ still count as unused, so $Q_i$ is independent of the
completion. Each tail vertex has $Q_i=0$, since all smaller
indices are its ancestors. Extract a factor of two for each
of the $h-s$ ordinary vertices and correct it by $1/2$ precisely
when $j\in H$ and $v_j=0$. Formula~\eqref{eq:prefixfactor}
follows from $2^{h-s-e(a,h)}/j_h=c_s/h!$, also valid for $h=0$.
\end{proof}

Fix $K\in\mathcal J$. Define the polynomial
\begin{equation}\label{eq:WB}
 W_K(t)=\sum_{\substack{I\in\mathcal J\\ I\subseteq K}}
  \frac{w(I)}{c_s} f(K\setminus I)(t-1)^{|K\setminus I|},
 \qquad c_sW_K(0)=u(K).
\end{equation}
To specify an order of integration, start with the tail vertices
$1,\ldots,s$. Insert each ordinary $j\in K$ with no ordinary
ancestor immediately after its $\tau_j$ tail ancestors, before
all tails if $\tau_j=0$. Break ties by decreasing index. Denote
the resulting list by $r_1,\ldots,r_l$. Since $\tau_j$ is
nonincreasing with $j$, the ordinary entries occur in decreasing
order of index. For $r_i\in D$ let $T_i$ consist of $r_i$ and all
its descendants in $K$ and put $n_i'=|T_i|$. Set $n_i'=1$ for
$r_i\in[s]$. The trees $T_i$ and the individual tail vertices
partition $K$.

\begin{lemma}[Weighted volume]\label{lem:volume}
For $t\ge1$ let $\mathcal R_K(t)$ consist of the points
$(y_j)_{j\in K}$ satisfying
\[
 \begin{gathered}
  0<y_j<1\quad(j\le s),\qquad 0<y_j<t\quad(j\in K\cap D),\\
  y_j<y_p\quad(j,p\in K,\ j\prec_a p).
 \end{gathered}
\]
With $x_i=y_{r_i}$ and $m_i=\min(1,x_{i+1},\ldots,x_l)$, we have
\[
 W_K(t)=\int_{\mathcal R_K(t)}
     \prod_{i:\,r_i\in H}\left(1-\tfrac12\ind{x_i<m_i}\right)
     \prod_{j\in K}dy_j.
\]
\end{lemma}
\begin{proof}
Ignore the hyperplanes on which two coordinates agree or one
equals $1$. The vertices below height $1$ form an ideal $I$
containing the tail. Each specified order on $I$ has volume
$1/|I|!$. The remaining coordinates contribute
$f(K\setminus I)(t-1)^{|K\setminus I|}$ by translation and scaling.
Comparisons across the cut hold automatically.

For $r_i\in H$ all later list entries are smaller incomparable
vertices. Every smaller incomparable vertex of $K$ off the list
belongs to a tree whose root occurs later, so comparison with that
root suffices. Consequently $x_i<m_i$ says precisely that $r_i\in I$
and $v_{r_i}=0$ in the order of $I$. The integrand therefore
assigns to each order the product in \eqref{eq:prefixfactor}.
Summing first over orders and then over $I$ gives \eqref{eq:WB}.
\end{proof}

\begin{proposition}[Factorization of the zero-fiber contribution]\label{prop:product}
Put $P_i=\sum_{h<i}n_h'$. For $K\in\mathcal J$,
\begin{equation}\label{eq:weightprod}
 (-1)^{|K|-s}u(K)=c_s
 \frac{\displaystyle\prod_{i:\,r_i\in D}
           f(T_i)\left(P_i+\tfrac12\ind{r_i\in H}n_i'\right)}
      {\displaystyle\prod_{i=1}^l(P_i+n_i')}.
\end{equation}
\end{proposition}
\begin{proof}
We integrate in the order $r_1,\ldots,r_l$ of Lemma~\ref{lem:volume}.
For a tail vertex $r_i$ the later entries are exactly its
descendants on the list, so $0<x_i<m_i$. At an ordinary root
$r_i$ with value $x$, integration over its descendants gives
the density $n_i'f(T_i)(t-x)^{n_i'-1}\,dx$. Indeed, the product
of the normalized extension counts of its child trees equals
$n_i'f(T_i)$ by interleaving their orders after the root.
No descendant of $r_i$ belongs to $H$.

After the first $i$ entries and their ordinary trees have been
integrated, the resulting factor depends on the remaining entries
only through $m_i$. Write it as $J_i(m_i,t)$, starting from
$J_0(y,t)=1$. For $t\ge1$ and $0\le y\le1$, the new entry with
value $x$ changes the previous upper bound to $\min(x,y)$.
At a tail vertex this gives
\[
 J_i(y,t)=\int_0^y J_{i-1}(x,t)\,dx .
\]
At an ordinary vertex put $N=n_i'$ and $\xi_i=\ind{r_i\in H}$.
Splitting at $x=y$ gives
\[
 J_i(y,t)=f(T_i)\left[
   (t-y)^NJ_{i-1}(y,t)
  +N(1-\xi_i/2)\int_0^y(t-x)^{N-1}J_{i-1}(x,t)\,dx\right].
\]
The first term comes from $y<x<t$, where the weight is one.
These recursions show that $J_i$ is polynomial in $y,t$. Hence
$J_l(1,t)=W_K(t)$ extends as a polynomial identity to $t=0$.

At $t=0$ the recursions send $J_{i-1}(y,0)=b\,y^{P_i}$ to
$J_i(y,0)=b'\,y^{P_i+n_i'}$, where
\begin{equation}\label{eq:intfactor}
 b'=b\begin{cases}
  1/(P_i+1),& r_i\in[s],\\[2pt]
  \displaystyle(-1)^{n_i'} f(T_i)
     \frac{P_i+\xi_i n_i'/2}{P_i+n_i'},& r_i\in D .
 \end{cases}
\end{equation}
Indeed, after extracting $(-1)^N$ the two ordinary terms give
$1-N(1-\xi_i/2)/(P_i+N)$. Multiplying the factors and using
$\sum_{i:\,r_i\in D}n_i'=|K|-s$ proves \eqref{eq:weightprod}.
For the empty list $W_\varnothing(t)=1$.
\end{proof}

\begin{theorem}[Exact support and signs]\label{thm:exact}
For every $T\subseteq D$,
\begin{equation}\label{eq:support}
 b_T\ne0\quad\Longleftrightarrow\quad B(a)\subseteq T.
\end{equation}
The sign of a nonzero coefficient is
$(-1)^{\sum_i(A_i+t_i(T))+d-|T|}$. Exactly $2^{d-b_*}$ terms
survive, and the bound $2^d$ is attained for every $0\le s\le k$.
\end{theorem}
\begin{proof}
We first show that for every $K\in\mathcal J$,
\begin{equation}\label{eq:usign}
 (-1)^{|K|-s}u(K)\ge0,\qquad
 u(K)\ne0\quad\Longleftrightarrow\quad K\cap B(a)=\varnothing.
\end{equation}
The inequality follows from Proposition~\ref{prop:product}. For a nonempty
list a factor in the numerator of \eqref{eq:weightprod} can vanish
only at $i=1$, since $P_i>0$ for $i>1$. It vanishes there precisely
when $r_1$ is ordinary and outside $H$.

The ordinary roots of the full forest belonging to $K$ have
$\tau_j=n_j=0$. They precede all other entries in the list and
satisfy
\[
 \kappa_j=a_j-2(j-1)=1+g_j-2s.
\]
These values are nondecreasing with $j$. Thus if any such roots
occur, the first entry has the largest value of $\kappa_j$ among
them. Its factor vanishes exactly when some such root satisfies
$\kappa_j>c$. In the absence of ordinary roots of the full forest,
a nonempty list begins with a tail vertex. This proves
\eqref{eq:usign}, including the empty case.

An ordinary root belongs to $K_T$ exactly when it is unmarked.
Using \eqref{eq:usign} in \eqref{eq:group} now gives the support
and the sign, since $k-|K_T|-|T|+|K_T|-s=d-|T|$.
The $d-b_*$ remaining marks are free. For sharpness take $c=1$
and $a=(0^s,1,\ldots,k-s)$ in the principal block of
$\osp(2k+2\mid2k)$. For $k>0$ the order is a chain by
\eqref{eq:21} and its root is a tail vertex or an ordinary vertex
at $1$. Thus $B(a)$ is empty, also for $k=0$.
\end{proof}

All tree factors in \eqref{eq:group} and \eqref{eq:weightprod}
are computed recursively by dividing the product of the child
factors by the tree size. In Example~\ref{ex:orders} the list for
$K=\{1,2\}$ is $2,1$, with $2\in H$. Hence $u(K)=-1/4$,
also obtained as $(2+1)/4-1$ in \eqref{eq:weights}. For the empty
core the resulting numerator is $\Pl=X_2^2-1/4$.

\subsection{Independence of the alternating sums}\label{sec:indep}
Distinct exponents can give dependent alternants. We isolate a
minor of the change to Euler characters whose determinant depends
only on the forest.

\begin{lemma}[A determinant for marked forests]\label{lem:mindet}
Let a rooted forest on $D=\{s+1,\ldots,k\}$ have increasing labels
along each path from a root. For $T\subseteq D$, let $C_j(T)$
consist of the vertices whose nearest marked ancestor is $j\in T$,
counting a marked vertex as its own ancestor. Put
\[
 m_j(T)=\sum_{\substack{\ell\in T\\\ell\ge j}}|C_\ell(T)|,\qquad
 F_S(T)=\prod_{j\in S}
   \bigl(m_j(T)-|\{\ell\in S:\ell>j\}|\bigr).
\]
With the same subset order for rows and columns,
\begin{equation}\label{eq:mindet}
 \det(F_S(T))_{T,S\subseteq D}
   =\prod_{T\subseteq D}\prod_{j\in T}|C_j(T)|>0 .
\end{equation}
\end{lemma}
\begin{proof}
Restrict both indices to subsets of $\{j,\ldots,k\}$ and denote
the resulting matrix by $M_j$, with $M_{k+1}=(1)$. List the sets
omitting $j$ first. For $T'\subseteq\{j+1,\ldots,k\}$, marking $j$
leaves all previously marked fibers unchanged, since $j$ cannot
be a descendant of a larger vertex. Hence $m_\ell$ is unchanged
for $\ell>j$, while $m_j$ increases by $|C_j(T'\cup\{j\})|$.
Writing $M=M_{j+1}$ gives
\[
 M_j=\begin{pmatrix}M&P\\M&Q\end{pmatrix},\qquad
 Q-P=\operatorname{diag}_{T'}\!\bigl(|C_j(T'\cup\{j\})|\bigr)M.
\]
Subtracting the top block row from the bottom one gives
$(\det M)^2$ times the product of the displayed diagonal entries.
The two copies of $\det M$ account for the previous fibers with
and without $j$ marked. Descending induction proves \eqref{eq:mindet}.
\end{proof}

\begin{proposition}\label{prop:indep}
The expressions $\mathcal K(T)$ for all $T\subseteq D$ are linearly
independent over $\C$, including those with $b_T=0$.
\end{proposition}
\begin{proof}
For even $m$ we may work on the nonnegative branch since $\iota$
is invertible. Keep the core fixed and take all compatible tuples
$x\le a$ in coordinatewise order. This finite set is closed under
taking sources by Theorem~\ref{thm:sharp}. Indeed, a tail can only
grow on passing to a source. In even orthogonal dimension a core
zero rules out signs throughout, and otherwise a signed predecessor
must have the chosen sign. In odd orthogonal dimension the tuple
determines the boundary sign. Thus \eqref{eq:51} for each such $x$
uses only Euler characters from the same set. Every nonempty path
increases the coordinate sum, and the empty path contributes $1$
on the diagonal. Ordering by that sum gives a unit lower triangular
matrix. Since a maximal highest weight in a relation detects its
own simple character, the simple characters and hence the $E_b$
in this set are independent.

Put $t_i=t_i(T)$ and $X_i=e^{\gamma_i}$. Use
\begin{equation}\label{eq:division}
 \frac{X_i^{t_i}}{1+X_i^{-1}}=
 \sum_{v=1}^{t_i}(-1)^{t_i-v}X_i^v
      +\frac{(-1)^{t_i}}{1+X_i^{-1}} .
\end{equation}
Choose the last fraction in $h$ positions, necessarily including
$[s]$. As in the proof of \eqref{eq:64}, repeated positive exponents
and core labels vanish. A simultaneous permutation of the ordinary
pairs puts the remaining fractions first and sorts the positive
exponents, without changing the Weyl sign. In the resulting list $d$
the fractions correspond to zeros. Its $i$th entry is at most $A_i$,
since the first $i$ unsorted entries were all bounded by $A_i$.
Put $b_i=\phi^{-1}(d_i)$. The division contributes the sign
$(-1)^{\sum_i(t_i-d_i)}$, and \eqref{eq:65} converts the term to
a multiple of $E_b$ after division by $Re^\rho$.

For each $S\subseteq D$ retain the column $b(S)$ whose positive
entries are $\{a_j:j\in S\}$. Deleting the tail vertices leaves
an increasing forest on $D$ with the same marked fibers. Since
$A_j$ increases strictly on $D$, we have
$m_j(T)=\#\{i:t_i(T)\ge A_j\}$ in Lemma~\ref{lem:mindet}.
Place the $A_j$ for $j\in S$ in decreasing order. Each earlier
placement has used one eligible position, so the number of choices
is $F_S(T)$, with a zero factor at the first failed placement.
The coefficient of $E_{b(S)}$ in $\mathcal K(T)/(Re^\rho)$ is thus
\begin{equation}\label{eq:eulerminor}
 (-1)^{\sum_i(t_i+A_i)+N(a)-N(b(S))}j_{k-|S|}\,F_S(T).
\end{equation}
The two signs involving $\sum_i d_i$ cancel. The remaining
row factor is $(-1)^{\sum_i(t_i+A_i)+N(a)}$ and the column factor
is $(-1)^{N(b(S))}j_{k-|S|}$. Both are nonzero. After dividing
them out, the selected columns give exactly the invertible matrix
in \eqref{eq:mindet}. A relation among the alternants would
therefore give a relation among its rows and must be trivial.
\end{proof}

\section{Character and dimension formulas}\label{sec:dim}

\subsection{The main theorem}\label{sec:main}
We give the explicit form of Theorem~\ref{thm:preview} and
specialize it at the identity. The finite differences of
Section~\ref{sec:diff} reduce the computation to the $k$ paired
directions. Section~\ref{sec:hankel} uses this reduction to express
each contribution by Hankel determinants.
Take the tuple $a$ and labels $A_i$ of Section~\ref{sec:tuple} and
the roots and shift $(\Gamma,\theta)$ of \eqref{eq:61}. For a negative
even target apply $\iota$ to these data for its positive partner.
In the forest of Lemma~\ref{lem:order} put
\[
 D=\{s+1,\ldots,k\},\qquad
 B(a)=\{j\in D:j\text{ is a root and } a_j>2(j-1)+c\}.
\]
For $B(a)\subseteq T\subseteq D$ let $t_i(T)$ be the label $A_j$
of the nearest marked ancestor $j\in T$, counting $i$ itself,
or zero in the absence of such a vertex. With zero set $K_T$ and
fibers $C_j(T)$ as in Section~\ref{sec:group}, put
\[
 \nu_T=\theta+\sum_i t_i(T)\gamma_i,\qquad
 b_T=(-1)^{\sum_i(A_i+t_i(T))+k-|K_T|-|T|}\,
        u(K_T)\prod_{j\in T}f(C_j(T)).
\]
Formula~\eqref{eq:weightprod} computes $u(K_T)$ and $f(C)$ is the
reciprocal of the product of the subtree sizes in $C$.
For $x$ in the weight space set
\begin{equation}\label{eq:71}
 P_0(x)=\prod_{\alpha\in\Delta_{\bar0}^+}
       \frac{(x,\alpha)}{(\rho_{\bar0},\alpha)},\qquad
 D_\Gamma(x)=\sum_{U\subseteq\Delta_{\bar1}^+\setminus\Gamma}
       P_0\left(x+\rho_{\bar1}-\sum_{\beta\in U}\beta\right).
\end{equation}
\begin{theorem}[Character and ordinary dimension]\label{thm:main}
For every finite-dimensional irreducible module of integral highest
weight $\lambda$ in the mixed base, one has
\begin{align}
 \ch L(\lambda)&=\frac1{Re^\rho}\!
   \sum_{B(a)\subseteq T\subseteq D} b_T
   \sum_{w\in W}\det(w)\,
      w\!\left(\frac{e^{\nu_T}}{\prod_{\gamma\in\Gamma}(1+e^{-\gamma})}\right),
       \label{eq:summarychar}\\
 \dim L(\lambda)&=\sum_{B(a)\subseteq T\subseteq D} b_T
   \sum_{U\subseteq\Delta_{\bar1}^+\setminus\Gamma}
       P_0\!\left(\nu_T+\rho_{\bar1}-\sum_{\beta\in U}\beta\right).
       \label{eq:summarydim}
\end{align}
There are $2^{k-s-|B(a)|}$ nonzero coefficients in this expansion.
The inner alternants are independent, and the same set $\Gamma$
is maximal for every $\nu_T$.
\end{theorem}
\begin{proof}
Theorems~\ref{thm:B}, \ref{thm:group} and \ref{thm:exact} give
\eqref{eq:summarychar}, the count and maximality. Independence
follows from Proposition~\ref{prop:indep}. To specialize, we use
the single-term computation of \cite[Corollary~A.5.3]{GH2}.
The product $\prod_{\beta\in\Delta_{\bar1}^+}
(e^{\beta/2}+e^{-\beta/2})$ is $W$-invariant since $W$ permutes the
pairs $\{\beta,-\beta\}$. Moving it inside the alternation gives
\[
 \frac{\KW(x,\Gamma)}{Re^\rho}=
 \frac{\displaystyle\A\left(e^{x+\rho_{\bar1}}
      \prod_{\beta\in\Delta_{\bar1}^+\setminus\Gamma}(1+e^{-\beta})\right)}
      {\displaystyle e^{\rho_{\bar0}}
      \prod_{\alpha\in\Delta_{\bar0}^+}(1-e^{-\alpha})}.
\]
For $x=\nu_T$ each exponent $v=x+\rho_{\bar1}-\sum_{\beta\in U}\beta$
in the expanded numerator satisfies
$v-\rho_{\bar0}=\lambda+\sum_i(t_i(T)-A_i)\gamma_i-\sum_{\beta\in U}\beta$,
an integral weight for $\mathfrak g_{\bar0}$. If $v$ is singular, both its alternation and
$P_0(v)$ vanish. Otherwise moving $v$ into the dominant chamber changes
both by the same sign. The even Weyl dimension formula therefore gives
$P_0(v)$ at the identity. Summing over $U$ and $T$ proves
\eqref{eq:summarydim}. This also proves Theorem~\ref{thm:preview}.
\end{proof}

\subsection{Finite differences and the exact directional degree}\label{sec:diff}
Put $D_0=\deg P_0=r(r-1+\delta)+n^2$. The sum over odd roots in
\eqref{eq:71} admits an evaluation in just $k$ directions.
For $u\in\Z_{\ge0}^k$ write $|u|=\sum_i u_i$ and
$u\cdot\gamma=\sum_i u_i\gamma_i$. For $k>0$ put
\[
 D_*=k(2r+2n-2k-1+\delta),\qquad
 w_\ell(D)=\sum_{q=\ell}^D 2^{-q}\binom{q+k-1}{q-\ell}
 \quad(0\le\ell\le D).
\]

\begin{theorem}[Ordinary dimension]\label{thm:C}
For $k>0$, with $T$ as in Theorem~\ref{thm:main}, we have
\begin{equation}\label{eq:72}
 \dim L(\lambda)=\sum_{T} b_TD_\Gamma(\nu_T)
 =2^{mn-k}\sum_{T} b_T
  \sum_{\substack{u\in\Z_{\ge0}^k\\|u|\le D_*}}
  (-1)^{|u|}w_{|u|}(D_*) P_0(\nu_T-u\cdot\gamma).
\end{equation}
For $k=0$ we have $\dim L(\lambda)=2^{mn}P_0(\lambda+\rho)$.
\end{theorem}

\begin{proof}[Reduction to a polynomial identity]
Let $T_\beta f(x)=f(x-\beta)=e^{-\partial_\beta}f(x)$, where
$\partial_\beta$ denotes directional differentiation. Since
$I-T_\beta$ lowers polynomial degree, $I+T_\beta$ is invertible on
polynomials. Using $2\rho_{\bar1}=\sum_{\beta\in\Delta_{\bar1}^+}\beta$,
we obtain from \eqref{eq:71}
\[
 D_\Gamma=e^{\partial_{\rho_{\bar1}}}
 \prod_{\beta\in\Delta_{\bar1}^+\setminus\Gamma}(I+T_\beta)P_0
 =2^{mn}\prod_{\gamma\in\Gamma}(I+T_\gamma)^{-1}H P_0 ,
\]
where $H=\prod_{\beta\in\Delta_{\bar1}^+}\cosh(\partial_\beta/2)$.
Each homogeneous part of $H$ commutes with $W$. A part of positive
order sends $P_0$ to a $W$-anti-invariant polynomial of degree below
$D_0$. Such a polynomial vanishes on every reflecting hyperplane and
is divisible by the product of their distinct defining forms, of
degree $D_0$. Hence $H P_0=P_0$. Expanding the commuting inverses
as geometric series in $(I-T_\gamma)/2$ now gives
\begin{align}
 D_\Gamma
 &=2^{mn-k}\left(\prod_{\gamma\in\Gamma}
        \frac{2}{1+e^{-\partial_\gamma}}\right)P_0
        \label{eq:73}\\
 &=2^{mn-k}\!\!\sum_{\substack{j\in\Z_{\ge0}^k\\|j|\le D_0}}
       2^{-|j|}\prod_{i=1}^k(I-T_{\gamma_i})^{j_i}P_0 .
       \label{eq:74}
\end{align}
For $k=0$, \eqref{eq:73} gives $D_\varnothing=2^{mn}P_0$.
\end{proof}

For $k>0$ restrict $P_0$ to the affine space through $x$ parallel
to the span of $\Gamma$ by putting $P_x(u)=P_0(x-u\cdot\gamma)$.

\begin{corollary}[Collecting the shifts]\label{cor:shift}
If $k>0$ and $\deg P_x\le D$, then
\begin{equation}\label{eq:75}
 D_\Gamma(x)=2^{mn-k}\!\!
 \sum_{\substack{u\in\Z_{\ge0}^k\\ |u|\le D}}
 (-1)^{|u|}w_{|u|}(D)P_x(u).
\end{equation}
\end{corollary}
\begin{proof}
At $x$ the product in \eqref{eq:74} applies the differences
$I-E_i$ to $P_x$ at zero, where $E_i f(u)=f(u+e_i)$ and $e_i$ is
the $i$th unit vector. Orders above $D$ vanish. At order $q$ the
coefficient of $(-1)^{|u|}P_x(u)$ before the factor $2^{-q}$ is
\[
 \sum_{\substack{j\ge u\\|j|=q}}\prod_i\binom{j_i}{u_i}
 =[z^q]\prod_i\frac{z^{u_i}}{(1-z)^{u_i+1}}
 =\binom{q+k-1}{q-|u|}\qquad(q\ge |u|).
\]
Summing over $q$ proves the formula.
\end{proof}

\begin{theorem}[Exact directional degree]\label{thm:cutoff}
Every nonzero $P_x$ has degree
\begin{equation}\label{eq:76}
 D_0-(r-k)(r-k-1+\delta)-(n-k)^2=D_* .
\end{equation}
\end{theorem}
\begin{proof}
The even roots supported on unpaired coordinates yield constant
factors. There are $(r-k)(r-k-1+\delta)$ positive roots of this
kind on the orthogonal side and $(n-k)^2$ on the symplectic side.
Every other even root lies on one side and meets at least one
paired coordinate. On that side distinct paired coordinates use
distinct $u_i$, so the linear part of the factor is nonzero.
The product of the linear parts and the constant factors is the leading form of
$P_x$ unless a constant factor vanishes, in which case $P_x=0$.
\end{proof}

\begin{proof}[Conclusion of the proof of Theorem~\ref{thm:C}]
By Theorem~\ref{thm:cutoff} we may take $D=D_*$ in \eqref{eq:75}
at each $x=\nu_T$. Substitution into the first equality of
\eqref{eq:72} gives the second.
\end{proof}

\begin{remark}\label{rem:KW}
The differences in \eqref{eq:74} also follow by applying
\cite[Lemma~3.1, (3.7)]{KW} to $P_x$, evaluating the rational
expression at $(1,\ldots,1)$ and multiplying by $2^{mn}$.
This keeps the $q=0$ contribution to $w_0(D)$ even for $k=1$.
Formula~\eqref{eq:76} makes the degree reduction of
\cite[Remark~3.3]{KW} explicit. It gives the exact total degree of
each nonzero restriction $P_x$, so all differences of higher total
order vanish. At a particular evaluation point, cancellations in
the sum of differences may permit a shorter computation. We make
no assertion of minimality for the truncation in \eqref{eq:72}.
\end{remark}

\subsection{A Hankel determinant formula for ordinary dimensions}\label{sec:hankel}
Assume $k>0$ and put $x(y)=v_{\rm core}+\sum_i y_i\gamma_i$.
Then $\nu_T=x(t_1(T)-\eta,\ldots,t_k(T)-\eta)$. Let $b_\eps,b_\delta$
be the ordered lists of unpaired coordinates on the two sides,
including any unpaired orthogonal zero. Set
\[
 R_*(z)=z^{1+\delta}\prod_{b\in b_\eps}(z^2-b^2)
                     \prod_{b\in b_\delta}(z^2-b^2),\qquad
 V(y)=(y_i^{2p})_{1\le i\le k,\,0\le p<k}.
\]

\begin{lemma}\label{lem:paired}
For a constant $C$ independent of $y$,
\begin{equation}\label{eq:77}
 P_0(x(y))=C\,(\det V(y))^2\prod_{i=1}^k R_*(y_i).
\end{equation}
\end{lemma}
\begin{proof}
For two lists $X,Y$ write
\[
 F(X,Y)=\prod_a X_a^\delta\prod_bY_b
     \prod_{a<a'}(X_a^2-X_{a'}^2)
     \prod_{b<b'}(Y_b^2-Y_{b'}^2).
\]
Pairing the even roots with opposite signs on their second coordinate
gives $P_0(X\mid Y)=F(X,Y)/F(\rho_{\bar0})$.
Write $\gamma_i=\sigma_i\eps_{p_i}+\tau_i\delta_{q_i}$ with
$\sigma_i,\tau_i=\pm1$. Move the pairs to the front in order $i$,
preserving the order of unpaired coordinates, by permutations
$\pi_\eps,\pi_\delta$. Since $F$ is alternating in each list, the
constant is
\[
 C=\det(\pi_\eps)\det(\pi_\delta)
    \prod_i(\sigma_i^\delta\tau_i)
    \frac{F(b_\eps,b_\delta)}{F(\rho_{\bar0})}.
\]
The paired coordinates are $\sigma_i y_i,\tau_i y_i$. For each
$i<j$ the orthogonal roots contribute $y_i^2-y_j^2$ and the
symplectic roots contribute the same factor. Their product over
$i<j$ is the square of the Vandermonde determinant in
$y_1^2,\ldots,y_k^2$. Each unpaired coordinate $b$ contributes
$y_i^2-b^2$ for pair $i$. The remaining powers give
$y_i^{1+\delta}$, proving \eqref{eq:77}.
\end{proof}

Put $\mathcal U=2/(1+e^{-\partial_z})$ on univariate polynomials and set
\[
 h_{ia}=\left[\mathcal U(z^{2a}R_*(z))\right]_{z=y_i}
 \quad(0\le a\le 2k-2),\qquad H_i=(h_{i,p+q})_{0\le p,q<k}.
\]
\begin{theorem}[Hankel determinant formula]\label{thm:det}
For $[k]=\{1,\ldots,k\}$ one has
\begin{equation}\label{eq:78}
 D_\Gamma(x(y))=2^{mn-k}C
 \sum_{S\subseteq[k]}(-1)^{k-|S|}
          \det\left(\sum_{i\in S}H_i\right).
\end{equation}
\end{theorem}
\begin{proof}
With $v(z)=(1,z^2,\ldots,z^{2k-2})^{\mathsf T}$ put
$B(z)=R_*(z)v(z)v(z)^{\mathsf T}$. Taking determinants in
$\sum_i w_i B(y_i)=V(y)^{\mathsf T}
\operatorname{diag}(w_iR_*(y_i))V(y)$ gives
\[
 [w_1\cdots w_k]\det\left(\sum_i w_iB(y_i)\right)
 =(\det V(y))^2\prod_i R_*(y_i).
\]
In this coefficient every product uses one entry from each $B(y_i)$.
The operator $T_{\gamma_i}$ sends $y_i$ to $y_i-1$, so the product
of operators in \eqref{eq:73} acts as $\prod_i\mathcal U_{y_i}$.
It replaces each $B(y_i)$ in the coefficient by $H_i$. Combining
\eqref{eq:73} and \eqref{eq:77} therefore gives
\begin{equation}\label{eq:hankelcoef}
 D_\Gamma(x(y))=2^{mn-k}C\,
 [w_1\cdots w_k]\det\!\left(\sum_{i=1}^k w_iH_i\right).
\end{equation}
Inclusion--exclusion at the indicator vectors of subsets of $[k]$
extracts this coefficient, since the only monomial of degree $k$
involving all variables is $w_1\cdots w_k$. This proves \eqref{eq:78}.
\end{proof}

The subset sum in \eqref{eq:78} uses $2^k-1$ nonempty subsets.
Evaluating the same polynomial at sign vectors allows us to pair
opposite vectors. We record the classical polarization identity
in the normalization needed here (cf.\ \cite[Lemma~2.4]{Jan}).

\begin{proposition}[Signed polarization formula]\label{prop:polar}
For $k\ge1$ and arbitrary complex $k\times k$ matrices
$H_1,\ldots,H_k$,
\begin{equation}\label{eq:polar}
 [w_1\cdots w_k]\det\!\left(\sum_{i=1}^k w_i H_i\right)
 =\frac{1}{2^{k-1}}
 \sum_{\substack{\epsilon\in\{-1,1\}^k\\ \epsilon_1=1}}
 \left(\prod_{i=1}^k\epsilon_i\right)
 \det\!\left(\sum_{i=1}^k\epsilon_i H_i\right).
\end{equation}
\end{proposition}
\begin{proof}
Write $P(w)=\det(\sum_iw_iH_i)=\sum_{|\alpha|=k}c_\alpha w^\alpha$.
Averaging over all sign vectors gives
\[
 \frac{1}{2^k}\sum_{\epsilon\in\{-1,1\}^k}
 \left(\prod_{i=1}^k\epsilon_i\right)P(\epsilon)
 =\sum_{|\alpha|=k} c_\alpha
   \prod_{i=1}^k\left(\frac12\sum_{u=\pm1}u^{\alpha_i+1}\right).
\]
The $i$th factor on the right equals $1$ if $\alpha_i$ is odd
and $0$ otherwise. Since the $k$ exponents sum to $k$, only
$\alpha=(1,\ldots,1)$ survives. Replacing $\epsilon$ by
$-\epsilon$ multiplies both $\prod_i\epsilon_i$ and $P(\epsilon)$
by $(-1)^k$. Each pair thus contributes twice the summand with
$\epsilon_1=1$, which gives \eqref{eq:polar}.
\end{proof}

\begin{corollary}[A signed Hankel determinant formula]\label{cor:signed}
For $k>0$ and the matrices $H_i$ of Theorem~\ref{thm:det},
\begin{equation}\label{eq:signed}
 D_\Gamma(x(y))=2^{mn-2k+1}C
 \sum_{\substack{\epsilon\in\{-1,1\}^k\\ \epsilon_1=1}}
 \left(\prod_{i=1}^k\epsilon_i\right)
 \det\!\left(\sum_{i=1}^k\epsilon_i H_i\right).
\end{equation}
Each alternant therefore requires at most $2^{k-1}$ Hankel
determinants of order $k$.
\end{corollary}
\begin{proof}
Substituting \eqref{eq:polar} into \eqref{eq:hankelcoef} gives
$2^{mn-k}/2^{k-1}=2^{mn-2k+1}$ as the power of two.
The $(p,q)$ entry of the signed sum of matrices is
$\sum_i\epsilon_i h_{i,p+q}$, which depends only on $p+q$.
Hence all $2^{k-1}$ sign choices give Hankel matrices.
\end{proof}

\begin{table}[htbp]
\centering
\caption{Bounds on the number of Hankel determinants per alternant.}
\label{tab:polar}
\small
\renewcommand{\arraystretch}{1.12}
\setlength{\tabcolsep}{5pt}
\begin{tabular*}{\linewidth}{@{\extracolsep{\fill}}l*{10}{r}@{}}
\toprule
Atypicality $k$ & 1 & 2 & 3 & 4 & 5 & 6 & 7 & 8 & 10 & 15\\
\midrule
Subsets, $2^k-1$ & 1 & 3 & 7 & 15 & 31 & 63 & 127 & 255 & $1\,023$ & $32\,767$\\
Signs, $2^{k-1}$ & 1 & 2 & 4 & 8 & 16 & 32 & 64 & 128 & 512 & $16\,384$\\
\bottomrule
\end{tabular*}
\end{table}

\begin{corollary}[Total number of determinants]\label{cor:total}
Let $k>0$, $d=k-s$ and $b_*=|B(a)|$. The dimension in
\eqref{eq:summarydim} can be computed using at most
$2^{d-b_*}\binom{D_*+k}{k}$ evaluations of $P_0$ or at most
\begin{equation}\label{eq:totalcost}
 2^{d-b_*}2^{k-1}=2^{2k-s-b_*-1}
\end{equation}
Hankel determinants of order $k$. If $b_*\ge t\ge0$, the latter
bound is at most $2^{2k-s-t-1}$.
\end{corollary}
\begin{proof}
Theorem~\ref{thm:exact} gives $2^{d-b_*}$ nonzero coefficients.
For each of them \eqref{eq:75} uses $\binom{D_*+k}{k}$ shifts,
while \eqref{eq:signed} uses $2^{k-1}$ sign vectors.
Table~\ref{tab:polar} compares the two determinant counts in
\eqref{eq:78} and \eqref{eq:signed}. For $b_*=0$ the signed bound
is $2^{2k-s-1}$. Each additional forced root halves this bound,
so even one forced root reduces it to at most $2^{2k-s-2}$.
\end{proof}

To compute the entries put $d=k-s$ and $M=2(r+n)-3+\delta$, the degree of
$z^{4k-4}R_*(z)$. The geometric series in \eqref{eq:74} in one
variable gives
\[
 h_{ia}=\sum_{b=0}^{M}(-1)^b
   \left(\sum_{q=b}^{M}2^{-q}\binom qb\right)
    (y_i-b)^{2a}R_*(y_i-b).
\]
Since $y_i\in\{-\eta,A_{s+1}-\eta,\ldots,A_k-\eta\}$, a table
of at most $(d+1)(M+1)$ values of $R_*$ suffices for all terms
of \eqref{eq:summarydim}.

\begin{corollary}[Repeated paired coordinates]\label{cor:repeat}
Suppose $k>0$ and the distinct values among $y_1,\ldots,y_k$ are
$v_1,\ldots,v_q$ with multiplicities $m_1,\ldots,m_q$.
Write $H(v)$ for $H_i$ at $y_i=v$. Put $\mathbf m=(m_1,\ldots,m_q)$
and let $\mathbf j=(j_1,\ldots,j_q)$ range over $0\le j_\ell\le m_\ell$.
Then, with $|\mathbf j|=\sum_\ell j_\ell$,
\begin{equation}\label{eq:repeat}
 D_\Gamma(x(y))=2^{mn-2k}C
 \sum_{\mathbf j}(-1)^{|\mathbf j|}
 \left(\prod_{\ell=1}^q\binom{m_\ell}{j_\ell}\right)
 \det\!\left(\sum_{\ell=1}^q (m_\ell-2j_\ell)H(v_\ell)\right).
\end{equation}
The number of determinants needed is at most
$\lfloor\frac12\prod_{\ell=1}^q(m_\ell+1)\rfloor\le 2^{k-1}$.
For a marking $T$ this bound becomes
\begin{equation}\label{eq:forestcost}
 \left\lfloor\frac{|K_T|+1}{2}
       \prod_{j\in T}(|C_j(T)|+1)\right\rfloor .
\end{equation}
If $y_1=\cdots=y_k=v$, then
\begin{equation}\label{eq:equaldet}
 D_\Gamma(x(v,\ldots,v))=2^{mn-k}C\,k!\det H(v).
\end{equation}
\end{corollary}
\begin{proof}
Use the full sign average in the proof of
Proposition~\ref{prop:polar}, with prefactor $2^{mn-k}C/2^k$.
Among the $m_\ell$ indices with $y_i=v_\ell$, choose $j_\ell$
negative signs. There are $\binom{m_\ell}{j_\ell}$ choices, each
giving the matrix contribution $(m_\ell-2j_\ell)H(v_\ell)$ and
the sign $(-1)^{j_\ell}$. This proves \eqref{eq:repeat}.

The summands for $\mathbf j$ and $\mathbf m-\mathbf j$ agree.
Indeed, the binomial factors are unchanged, and both the sign
and the determinant acquire a factor $(-1)^k$. The only possible
fixed point is $\mathbf m/2$, where the matrix is zero. Thus at most
$\lfloor\frac12\prod_\ell(m_\ell+1)\rfloor$ determinants suffice.
The inequality follows from $m_\ell+1\le2^{m_\ell}$.
For a marking $T$, the value $-\eta$ occurs $|K_T|$ times and
$A_j-\eta$ occurs $|C_j(T)|$ times for each $j\in T$.
This gives \eqref{eq:forestcost}, also when $K_T$ is empty.

For one value $v$, the determinant in \eqref{eq:hankelcoef} is
$(w_1+\cdots+w_k)^k\det H(v)$. The coefficient of
$w_1\cdots w_k$ is $k!\det H(v)$. This proves \eqref{eq:equaldet}
and completes the proof of Theorem~\ref{thm:previewdim}.
\end{proof}

For comparison, grouping the subsets in \eqref{eq:78} by
$j_\ell=|\{i\in S:y_i=v_\ell\}|$ gives
\[
 D_\Gamma(x(y))=2^{mn-k}C
 \sum_{\mathbf j}(-1)^{k-|\mathbf j|}
 \left(\prod_{\ell=1}^q\binom{m_\ell}{j_\ell}\right)
 \det\!\left(\sum_{\ell=1}^q j_\ell H(v_\ell)\right).
\]
Omitting $\mathbf j=0$ leaves $\prod_\ell(m_\ell+1)-1$ terms.
For $k=6$ the uniform bound falls from $63$ subsets to $32$ sign
choices. With multiplicities $(3,3)$, the $15$ nonzero count
vectors in the subset formula are replaced by $8$ complementary
pairs in \eqref{eq:repeat}. The bounds for $(4,2)$ and $(5,1)$
fall from $14$ and $11$ to $7$ and $6$, respectively.
Six equal coordinates give one determinant by \eqref{eq:equaldet}.

\begin{remark}[Euler polynomial entries]\label{rem:eulerpoly}
Define the Euler polynomials by
\[
 \frac{2e^{zt}}{1+e^t}=\sum_{d\ge0}E_d(z)\frac{t^d}{d!}.
\]
Acting coefficientwise on $e^{zt}$ gives
$\mathcal U e^{zt}=2e^{(z+1)t}/(1+e^t)$, since
$e^{-\partial_z}$ translates $z$ to $z-1$. Thus
$\mathcal U z^d=E_d(z+1)$. If $R_*(z)=\sum_\ell r_\ell z^\ell$,
then
\begin{equation}\label{eq:eulerentry}
 H(v)_{pq}=\sum_\ell r_\ell E_{2p+2q+\ell}(v+1),
 \qquad 0\le p,q<k .
\end{equation}
For $R_*(z)=z$ the entry is simply $E_{2p+2q+1}(v+1)$.
The shift by one comes from the direction of the translation
in \eqref{eq:73}.
\end{remark}

\begin{remark}[Mixed discriminants]\label{rem:mixed}
We use the normalization
$\operatorname{MD}(H,\ldots,H)=\det H$ for the mixed discriminant.
The subset sum in \eqref{eq:78} and the signed average in
\eqref{eq:polar} both equal
\[
 [w_1\cdots w_k]\det\left(\sum_{i=1}^k w_iH_i\right)
     =k!\operatorname{MD}(H_1,\ldots,H_k).
\]
For the multiplicities in Corollary~\ref{cor:repeat}, set
$z_\ell=\sum_{i:y_i=v_\ell}w_i$. Extracting the square-free monomial
from each $z_\ell^{m_\ell}$ gives
\begin{equation}\label{eq:coefficient}
 D_\Gamma(x(y))=2^{mn-k} C\left(\prod_{\ell=1}^q m_\ell!\right)
 [z_1^{m_1}\cdots z_q^{m_q}]
 \det\!\left(\sum_{\ell=1}^q z_\ell H(v_\ell)\right).
\end{equation}
Indeed, each group of $m_\ell$ variables can occur once each in
$m_\ell!$ orders. The coefficient vanishes for any other degree
in that group.
\end{remark}

For fixed atypicality, the number and order of the determinants
are bounded independently of the rank and the gaps between crosses.
The rank still enters through $R_*$ and the construction of the
matrix entries. The sizes of the numbers in these entries also
depend on the highest weight. Similarly, the count in
Theorem~\ref{thm:exact} counts alternants, each of which involves
a Weyl group sum. These counts give no uniform bound on the total
arithmetic or bit complexity of evaluating a dimension or extracting
a weight multiplicity.

\section{Single alternants and applications}\label{sec:examples}

\subsection{The case of positive exponents}\label{sec:forest}
Suppose $k>0$, $s=0$ and $a_1>c$. Let $U$ be the root set of
$\mathcal F$. The suffix bound \eqref{eq:45} gives $Q_i\ge a_1>c$
in every order. Thus for every $h$, including zero,
\begin{equation}\label{eq:factorial}
 2^{M_h(\sigma)-e(a,h)}/j_h=1/h!.
\end{equation}
In particular $w(I)=f(I)$. For an ideal $K$ of size $p$, cutting
each of its extensions after $h$ entries gives
$\sum_{I\subseteq K,\ |I|=h}e(I)e(K\setminus I)=e(K)$, with $I$
ranging over ideals. Hence $u(K)=f(K)\sum_{h=0}^p(-1)^{p-h}
\binom ph=\ind{K=\varnothing}$. Exactly the $T\supseteq U$ survive,
and \eqref{eq:group} reduces to
\begin{equation}\label{eq:forest}
 Re^\rho\ch L(\lambda)=
 \sum_{U\subseteq T\subseteq D}(-1)^{\sum_i(A_i+t_i(T))+k-|T|}
     \left(\prod_{j\in T} f(C_j(T))\right)\mathcal K(T).
\end{equation}
This is the coefficient rule of Sergeev's graph polynomial
\cite[Definition~4.12 and Theorem~5.3]{S1}. Cutting the edges
entering $T\setminus U$ leaves $k-|T|$ edges. Interleaving
the component orders gives $k!\prod_{j\in T}f(C_j(T))$ extensions.
The monomial with powers $t_i(T)-A_i$ evaluated at $-e^{\gamma_i}$
accounts for the remaining sign. In particular the labels used here
are $A_i$, even when there are gaps from the core.

\subsection{Consecutive crosses}\label{sec:one}
In the general linear case, Sergeev's segment formula
\cite[Theorem~5.6 and Example~5.8]{S1} assigns a common maximum
to the vertices of a segment. Here we test consecutiveness
after deleting the core, then restore the actual labels with
$\phi$. The resulting exponent can lie outside the family of
Proposition~\ref{prop:indep}. This flexibility allows an entire
sum of independent alternants to be expressed as one alternant.

\begin{theorem}[A single alternant]\label{thm:one}
Keep $s=0$, $k>0$ and $a_1>c$. Suppose the sites in each component
$C$ of the forest are the consecutive integers ending at $q_C$.
Put $U_i=\phi(q_C)$ for $i\in C$. Then
\begin{equation}\label{eq:one}
 Re^\rho\ch L(\lambda)=
 \frac{(-1)^{\sum_i(A_i+U_i)}}{\prod_C |C|!}
 \KW\left(\theta+\sum_i U_i\gamma_i,\Gamma\right).
\end{equation}
\end{theorem}
\begin{proof}
Each component is a chain by \eqref{eq:21}. Fix a source with $h$
zeros. Distribute its distinct positive entries among the chains,
with at most $|C|$ entries in $C$, each at most $q_C$. Fill the
remaining $h_C$ places at the beginning of that chain with zeros.
The positive entries occur in increasing order. An entry with
$\ell$ successors is at most $q_C-\ell$, exactly the site of its
vertex. Thus these distributions encode precisely the admissible
orders in Theorem~\ref{thm:A}. The positive entries force their
interleaving, and the zero prefixes admit $h!/\prod_C h_C!$
shuffles. By \eqref{eq:factorial} a distribution contributes
$j_h/\prod_C h_C!$ to $\dc(a,b)$.

Expand the proposed right side by \eqref{eq:division}. Discard
ties and core labels as before. After applying $\phi^{-1}$ to the
positive exponents the same distributions occur. Equal upper
bounds in $C$ give $|C|!/h_C!$ placements. The factorials in
\eqref{eq:one} and the factor $j_h$ from conversion to $E_b$ give
the preceding magnitude. The sign computation of
\eqref{eq:eulerminor} with $t_i=U_i$ cancels the prefactor sign
and leaves $(-1)^{N(a)-N(b)}$. This recovers \eqref{eq:51}.
\end{proof}

There is also a dimension formula in which the component
factorials disappear. Write $\mathcal B$ for the set of components,
$v_B=\phi(q_B)-\eta$ for $B\in\mathcal B$ and use $C$ for the
constant in Lemma~\ref{lem:paired}. In \eqref{eq:one} the value
$v_B$ occurs $|B|$ times. Substitution into \eqref{eq:coefficient}
therefore yields
\begin{equation}\label{eq:componentdim}
 \dim L(\lambda)=
 (-1)^{\sum_i(A_i+U_i)}2^{mn-k} C
 \left[\prod_{B\in\mathcal B} z_B^{|B|}\right]
 \det\!\left(\sum_{B\in\mathcal B}z_B H(v_B)\right).
\end{equation}
For a single tree the coefficient is simply $\det H(v_B)$.

The Kac--Wakimoto formula for a tame module uses a Borel
subalgebra for which a maximal orthogonal isotropic set consists
of simple roots perpendicular to the shifted highest weight
\cite{CK}. In \eqref{eq:one} the positive system stays fixed while
the exponent changes. Perpendicularity to $\Gamma$ is preserved,
but the new exponent need not be a shifted highest weight for
this positive system. The next family illustrates the distinction.

\subsection{A family in the principal block}\label{sec:family}
In the positive branch of $\osp(2k\mid2k)$ take integers $k\ge1$,
$N\ge0$ and
\[
 \lambda_N=(N+k,\ldots,N+1\mid N+k,\ldots,N+1).
\]
Here $\rho=\theta=0$, $s=c=0$, $a_i=A_i=N+i$ and
$\gamma_i=\eps_{k+1-i}+\delta_{k+1-i}$. The arches form one chain.
A subset of $\{1,\ldots,N+k\}$ with at most $k$ elements gives
a source by sorting and padding on the left with zeros. Indeed its
$i$th entry is at most $N+k-(k-i)=a_i$, and every source occurs
once by Theorem~\ref{thm:sharp}. Thus there are
$\sum_{j=0}^k\binom{N+k}{j}$ nonzero Euler coefficients.

The grouped formula has $2^{k-1}$ terms, one for each partition
into consecutive blocks. A block $[p,q]$ of length $l$ receives
exponent $N+p$ on all its vertices. Its coefficient factor in
\eqref{eq:forest} is $(-1)^{l-1+\binom l2}/l!$, since the sum of
the differences from the original labels is $\binom l2$.
Alternatively, \eqref{eq:one} gives a single exponent list with
all entries $N+k$ and coefficient $(-1)^{\binom k2}/k!$.
For $k>1$ this list lies outside the independent family of
Proposition~\ref{prop:indep}.

For $k=3$ write $K_{uvw}=\KW((N+u)\gamma_1+(N+v)\gamma_2+
(N+w)\gamma_3,\Gamma)$. Then
\[
 Re^\rho\ch L(\lambda_N)=K_{123}+\tfrac12 K_{122}
             +\tfrac12 K_{113}-\tfrac16 K_{111}=-\tfrac16 K_{333}.
\]
For $N=100$ the Euler count is $1+103+5\,253+176\,851=182\,208$.
Table~\ref{tab:counts} compares all three expansions as $N$ varies.

\begin{table}[htbp]
\centering
\caption{Numbers of nonzero terms for $\lambda_N$ in $\osp(6\mid6)$.}
\label{tab:counts}
\small
\renewcommand{\arraystretch}{1.12}
\begin{tabular}{@{}lrrrrrrr@{}}
\toprule
$N$ & 0 & 1 & 5 & 10 & 20 & 50 & 100\\
\midrule
Euler characters in \eqref{eq:51} & 8 & 15 & 93 & 378 & $2\,048$ & $24\,858$ & $182\,208$\\
Forest alternants in \eqref{eq:forest} & 4 & 4 & 4 & 4 & 4 & 4 & 4\\
Single alternant in \eqref{eq:one} & 1 & 1 & 1 & 1 & 1 & 1 & 1\\
\bottomrule
\end{tabular}
\end{table}

\begin{proposition}\label{prop:nontame}
For $k\ge2$ and $N\ge0$ the module $L(\lambda_N)$ is not tame.
Moreover, the exponent $\xi_N=(N+k)\sum_i\gamma_i$ in
\eqref{eq:one} cannot be the shifted highest weight of a
finite-dimensional module in the mixed base.
\end{proposition}
\begin{proof}
Pass from the mixed word $(\delta\eps)^k$ to the standard word
$\delta^k\eps^k$ by interchanging adjacent letters $\eps_i,\delta_j$
with $i<j$. At each step the odd reflection leaves the shifted
highest weight unchanged by \cite[\S4.9]{GH2}, since
\[
 (\lambda_N+\rho,\eps_i-\delta_j)=2N+2k+2-i-j>0.
\]
In our coordinate order the standard Weyl vector and the resulting
highest weight are
\[
 \begin{aligned}
 \rho_{\rm st}&=(k-1,k-2,\ldots,0\mid 0,-1,\ldots,1-k),\\
 \lambda_N^{\rm st}
    &=\lambda_N+\rho-\rho_{\rm st}
      =\bigl((N+1)^k\mid (N+k)^k\bigr),
 \end{aligned}
\]
where a superscript on an entry denotes repetition. This is the
standard weight attached to the $(k\mid k)$-hook partition
$\bigl((N+k)^k,k^{N+1}\bigr)$ in the notation of \cite{CK}.
Its last orthogonal coordinate is $N+1>0$. By
\cite[Theorem~3.6(ii)]{CK}, tameness in this case would require
atypicality one, whereas the atypicality is $k$. Equivalently,
the diagram is already core-free and its weight is nonzero, so
it is not a Kostant weight in the sense of
\cite[\S\S3.5.3--3.5.4]{GH2}.

If $\xi_N$ were a shifted highest weight in the mixed base, the
same reflections would preserve it, since
$(\xi_N,\eps_i-\delta_j)=2(N+k)>0$. The orthogonal coordinates
of $\xi_N-\rho_{\rm st}$ would then be
$(N+1,N+2,\ldots,N+k)$. They violate dominance for
$\eps_1-\eps_2$, which is necessary for finite dimensionality.
\end{proof}

\begin{corollary}[A single Hankel determinant of Euler polynomials]\label{cor:single}
Let $k\ge1$ and $N\ge0$ be integers. In the mixed base
$(\delta\eps)^k$ of $\osp(2k\mid2k)$ let $L(\lambda_N)$ be the
irreducible module of highest weight
\[
 \lambda_N=(N+k,\ldots,N+1\mid N+k,\ldots,N+1).
\]
Define the classical Euler polynomials by
$\displaystyle 2e^{xt}/(1+e^t)=\sum_{j\ge0}E_j(x)t^j/j!$.
Then the ordinary dimension is
\begin{equation}\label{eq:singlehankel}
 \dim L(\lambda_N)=
 \frac{(-1)^{\binom{k}{2}}\,2^{2k^2-1}}{\prod_{j=0}^{2k-1}j!}
 \det\!\bigl(E_{2p+2q+1}(N+k+1)\bigr)_{0\le p,q<k}.
\end{equation}
For every $k\ge2$ these modules form an infinite family of
non-tame modules of atypicality $k$.
\end{corollary}

\begin{proof}
The exponent in \eqref{eq:one} has all paired coordinates equal
to $N+k$. Since the core is empty, $R_*(z)=z$, so
\eqref{eq:eulerentry} gives precisely the displayed Hankel matrix.
The two coordinate permutations in Lemma~\ref{lem:paired} are
both reversals, and the signs within the pairs are positive.
The factor $k!$ in \eqref{eq:equaldet} cancels the denominator
$k!$ in \eqref{eq:one}. The scalar multiplying the determinant
is therefore $(-1)^{\binom{k}{2}}2^{2k^2-k}/F(\rho_{\bar0})$.

Now $\rho_{\bar0}=(k-1,\ldots,0\mid k,\ldots,1)$. The orthogonal
and symplectic factors with largest coordinate $i$ are respectively
\[
 \prod_{j=0}^{i-1}(i^2-j^2)=i(2i-1)!=\frac{(2i)!}{2},
 \qquad i\prod_{j=1}^{i-1}(i^2-j^2)=(2i-1)! .
\]
Combining the even and odd factorials gives
\[
 F(\rho_{\bar0})=
 \left(\prod_{i=1}^{k-1}\frac{(2i)!}{2}\right)
 \left(\prod_{i=1}^{k}(2i-1)!\right)
 =2^{1-k}\prod_{j=0}^{2k-1}j! .
\]
Thus $2^{2k^2-k}/F(\rho_{\bar0})=2^{2k^2-1}/\prod_{j=0}^{2k-1}j!$.
This proves \eqref{eq:singlehankel}. The non-tameness assertion
follows from Proposition~\ref{prop:nontame}, completing the proof
of Theorem~\ref{thm:previewone}.
\end{proof}

The dimension formula gives the following consequence for classical
Euler polynomials.

\begin{corollary}[Sign and integrality of Euler polynomial determinants]
\label{cor:euledet}
For integers $k\ge1$ and $N\ge0$, set
\[
 \Delta_k(N)=\det\!\bigl(E_{2p+2q+1}(N+k+1)\bigr)_{0\le p,q<k}.
\]
Then
\begin{equation}\label{eq:eulersign}
 (-1)^{\binom{k}{2}}\Delta_k(N)>0,\qquad
 \frac{2^{2k^2-1}}{\prod_{j=0}^{2k-1}j!}\,\Delta_k(N)\in\Z .
\end{equation}
In particular, $\Delta_k(N)$ is positive for $k\equiv0,1\pmod4$
and negative for $k\equiv2,3\pmod4$, independently of $N$.
\end{corollary}
\begin{proof}
By \eqref{eq:singlehankel},
\[
 (-1)^{\binom{k}{2}}
 \frac{2^{2k^2-1}}{\prod_{j=0}^{2k-1}j!}\,\Delta_k(N)
 =\dim L(\lambda_N)\in\Z_{>0}.
\]
The factor $2^{2k^2-1}/\prod_{j=0}^{2k-1}j!$ is positive. Removing the sign preserves
integrality, and the parity of $\binom{k}{2}$ gives the asserted
residue classes.
\end{proof}

For $k=1$, \eqref{eq:singlehankel} reads
$2E_1(N+2)=2N+3$. Section~\ref{sec:numerical} checks the first
non-tame case $k=2$, $N=0$ against the two-term forest expansion.

\subsection{A tail and a branching tree}\label{ex:branch}
Take the empty core of $\osp(10\mid10)$ and $a=A=(0,2,3,5,9)$.
The arch intervals in Figure~\ref{fig:arches} are
\[
 [0,1],\quad[2,7],\quad[3,4],\quad[5,6],\quad[9,10].
\]
Here $c=0$, $s=1$, $D=\{2,3,4,5\}$ and $B(a)=\{5\}$. Theorem~\ref{thm:exact} gives
$2^{4-1}=8$ terms. For $T=\{5\}$
the zero set $K_T=\{1,2,3,4\}$ gives the list $(2,1)$ in
Proposition~\ref{prop:product}, with sizes $(3,1)$. The tree at $2$
has two linear extensions, and $\kappa_2=0=c$, so $2\in H$. Hence
\[
 u(K_T)=-\frac{(2/3!)\,(3/2)}{3\cdot4}=-\frac1{24}.
\]
The positive fiber is a singleton and the sign in \eqref{eq:group}
is positive, giving $b_{\{5\}}=-1/24$. Marking $2$ as well gives
$t=(0,2,2,2,9)$. Now $u(\{1\})=1$, so $b_{\{2,5\}}=1/3$.

This example also illustrates the effect of repeated coordinates.
Corollary~\ref{cor:total} gives a bound of $8\cdot2^4=128$
determinants. For $T=\{5\}$ the multiplicities are $(4,1)$,
so \eqref{eq:forestcost} gives $\lfloor 5\cdot2/2\rfloor=5$.
For $T=\{2,5\}$ they are $(1,3,1)$, giving $8$. More generally,
if exactly $h$ of the two children $3,4$ are marked, the bounds
for $h=0,1,2$ are $5,8,12$ when $2$ is unmarked and $8,12,16$
when $2$ is marked. Summing over the eight markings gives
\[
 (5+2\cdot8+12)+(8+2\cdot12+16)=81 .
\]

\subsection{Dimension calculations and the natural module}\label{sec:numerical}

\begin{example}[The natural module of $\osp(3\mid2)$]\label{ex:natural}
Let $V$ be the natural module. Its even part has weights
$\eps_1,0,-\eps_1$ and its odd part has weights $\delta_1,-\delta_1$,
all of multiplicity one. Thus $\dim V=3+2=5$ independently of the
character formula.

In the mixed base $V=L(\eps_1)$. As in Example~\ref{ex:alignment},
write $\beta=\eps_1-\delta_1$ and $\gamma=\eps_1+\delta_1$.
Here $k=1$, $s=0$, $a=A=(1)$ and $c=1$. The numerator is
$\Pl(X)=X_1+1/2$, so the two exponents are $\gamma/2$ and
$-\gamma/2$ with coefficients $1$ and $1/2$. We have
$\rho_{\bar1}=(1\mid1/2)$, $P_0(u\mid w)=2uw$ and
$\Delta_{\bar1}^+\setminus\Gamma=\{\beta,\delta_1\}$. Therefore
\[
 D_\Gamma(v\gamma)
 =2\sum_{i,j\in\{0,1\}}
    (v+1-i)(v+\tfrac12+i-j)=8v(v+1).
\]
At $v=1/2$ the four subset contributions are $3,0,2,1$, in the
order $\varnothing,\{\delta_1\},\{\beta\},\{\beta,\delta_1\}$.
At $v=-1/2$ they are $0,-1,-1,0$. Formula~\eqref{eq:summarydim}
thus gives
\[
 D_\Gamma(\gamma/2)+\tfrac12D_\Gamma(-\gamma/2)
 =6+\tfrac12(-2)=5.
\]
\end{example}

\noindent\emph{The first non-tame case.}
For $\osp(4\mid4)$ and $\lambda=(2,1\mid2,1)$ the two ways
to partition the chain into consecutive blocks give the exponent lists $(1,2)$
and $(1,1)$ with coefficients $1$ and $1/2$. Here $C=1/6$,
$R_*(z)=z$. Write $h_a(y)=[\mathcal U(z^{2a}R_*(z))]_{z=y}$.
For $k=2$, \eqref{eq:signed} reads
\[
 D_\Gamma(x(y))=2^{mn-3}C
 \bigl(\det(H_1+H_2)-\det(H_1-H_2)\bigr).
\]
Expanding the two determinants gives
\[
 D_\Gamma(x(y))=2^{mn-2}C\bigl(h_0(y_1)h_2(y_2)
   +h_2(y_1)h_0(y_2)-2h_1(y_1)h_1(y_2)\bigr).
\]
At $y=1,2$ the triples $(h_0,h_1,h_2)$ are respectively
$(3/2,9/4,3/2)$ and $(5/2,55/4,125/2)$. Hence
\[
 \det(H(1)+H(2))=0,\qquad \det(H(1)-H(2))=-285/4 .
\]
It follows that $D_\Gamma(x(1,2))=2^5(285/4)/6=380$.
By \eqref{eq:equaldet}, $D_\Gamma(x(1,1))=2^6\cdot2\det H(1)/6=-60$.
The dimension is $380+\tfrac12(-60)=350$.
At $N=0$ the single determinant in
\eqref{eq:singlehankel} gives
\[
 -\frac{2^7}{0!\,1!\,2!\,3!}
   \det\begin{pmatrix}5/2&55/4\\55/4&125/2\end{pmatrix}
   =-\frac{32}{3}\left(-\frac{525}{16}\right)=350.
\]
After division by $Re^\rho$ each
alternant represents a virtual character of the even subalgebra,
so its value at the identity may be negative.

\smallskip
\noindent\emph{An odd orthogonal dimension with a nonempty core.}
Return to the $\osp(7\mid4)$ weight of Example~\ref{ex:core}.
Recall that $F=\{1\}$, $a=(0,1)$ and $A=(0,2)$.
Here $\gamma_1=\eps_3-\delta_2$, $\gamma_2=\eps_1+\delta_1$
and $c=1$. There is one order, with $Q=(0,1)$, so
\[
 \Pl(X)=\frac{X_2^2-1}{j_1}+\frac1{j_2}
       =\tfrac12X_2^2-\tfrac38 .
\]
Now $C=1/1080$, $R_*(z)=z^2(z^2-1/4)$ and $y_i=t_i-1/2$.
The two values of $D_\Gamma$ at $(-1/2,3/2)$ and $(-1/2,-1/2)$
are $424$ and $8$. Thus $\dim L(\lambda)=\tfrac12(424)-\tfrac38(8)=209$.

\subsection{Checks in small rank}\label{sec:checks}
Table~\ref{tab:checks} covers both even branches and all three
boundary conventions. The marked term comes first in each sum.
\begin{table}[!htb]
\centering
\caption{Independent dimension checks. Here $V$ is the natural module.}
\label{tab:checks}
\small
\renewcommand{\arraystretch}{1.08}
\begin{tabular}{@{}llllrl@{}}
\toprule
$\mathfrak g$ & $\lambda$ & $(k,s)$ & $(\delta,z)$ &
  \eqref{eq:summarydim} & Module and dimension \\
\midrule
$\osp(2\mid2)$ & $\delta_1$ & $(0,0)$ & $(0,1)$ & $4$ & $V$, $4$\\
$\osp(2\mid2)$ & $\delta_1\pm\eps_1$ & $(1,0)$ & $(0,0)$ & $3$ & $Q_\pm$, $3$\\
$\osp(3\mid2)$ & $\eps_1$ & $(1,0)$ & $(1,0)$ & $6+\tfrac12(-2)$ & $V$, $5$\\
$\osp(4\mid2)$ & $\eps_1$ & $(1,1)$ & $(0,0)$ & $6$ & $V$, $6$\\
$\osp(4\mid2)$ & $\eps_1+\delta_1$ & $(1,0)$ & $(0,1)$ &
  $18+\tfrac12(-2)$ & adjoint, $17$\\
$\osp(4\mid4)$ & $0$ & $(2,2)$ & $(0,0)$ & $\tfrac14(4)$ & trivial, $1$\\
\bottomrule
\end{tabular}
\end{table}

Example~\ref{ex:natural} gives the third row. For the adjoint row we have $\rho=0$, $a=A=(1)$,
$\Gamma=\{\eps_1+\delta_1\}$ and $\Pl=X_1+1/2$.
Here $P_0(x_1,x_2\mid y)=(x_1^2-x_2^2)y$. At
$x=(u,0\mid u)$ the three remaining odd roots are
$\eps_1-\delta_1$ and $\delta_1\pm\eps_2$. Since
$\rho_{\bar1}=(1,0\mid1)$, their eight subset contributions give
\[
 D_\Gamma(x)=
 \sum_{a,b,d\in\{0,1\}}
 \big((u+1-a)^2-(b-d)^2\big)(u+1+a-b-d)
 =8u^3+12u^2-2 .
\]
Thus the two inner sums are $18$ at $u=1$ and $-2$ at $u=0$.
Independently, the adjoint dimension is $6+3+4\cdot2=17$.

For the two signs in the second row, consider the supersymmetric
square of the natural $\osp(2\mid2)$-module. Its even part is
$S^2V_{\bar0}\oplus\bigwedge^2 V_{\bar1}$ and its odd part is
$V_{\bar0}\otimes V_{\bar1}$. The two-dimensional zero-weight
space maps onto $\C$ by contraction. The inverse form defines an
invariant tensor in its kernel since $\operatorname{sdim}V=0$.
Dividing the kernel by the line of this tensor leaves six
one-dimensional weight spaces.
Let $Q_+$ be the sum of the spaces of weights
$2\eps_1,\eps_1+\delta_1,\eps_1-\delta_1$ and $Q_-$ the sum for
the opposite weights. Both are submodules since no root joins the
two triples. Each restricts to a line and an irreducible doublet
for the even subalgebra. A proper nonzero submodule would give a
one-dimensional subquotient of weight $\pm2\eps_1$, impossible
because $[\mathfrak g_{\bar1},\mathfrak g_{\bar1}]=\mathfrak g_{\bar0}$. Thus $Q_\pm$
are simple with highest weights $\delta_1\pm\eps_1$.

\section*{Funding}
This work was supported by the National Natural Science Foundation
of China [grant number 12671036].

\section*{Acknowledgements}
The authors used ChatGPT (OpenAI, including GPT-6 for this revision)
to discuss mathematical arguments, assist with calculations, and
draft and edit the manuscript, including the presentation of proofs.
The authors directed this work and are responsible for reviewing
the output and for the accuracy of the proofs, calculations,
references and final text.

\end{document}